\documentclass[11pt,a4paper]{article}
\usepackage[vmargin=24mm,hmargin=25mm]{geometry}
\usepackage{amsmath,amssymb,amsthm}
\allowdisplaybreaks[2]
\numberwithin{equation}{section}

\newtheorem{theorem}{Theorem}[section]
\newtheorem{proposition}[theorem]{Proposition}

\newtheorem{lemma}{Lemma}[section]
\newtheorem{remark}{Remark}[section]

\newcommand{\norm}[1]{\lVert#1\rVert}
\newcommand{\dx}{\partial_x}

\newcommand{\dd}{\mathrm d}

\begin{document}
 \medskip

\centerline{\Large\bf  Global regularity for the 2D MHD equations with horizontal }

\smallskip
\centerline{\Large\bf
 dissipation and horizontal
magnetic diffusion}

\bigskip

\centerline{Qian Li$^{1}$, \ \ Zhuan Ye$^{2}$}

\medskip
\centerline{$^1$  School of Mathematics, China University of Mining and Technology,}
 \centerline{
Xuzhou 221116, Jiangsu, China}

\smallskip
\smallskip

\centerline{$^2$ Department of Mathematics and Statistics, Jiangsu Normal University,
}

\centerline{101 Shanghai Road, Xuzhou 221116, Jiangsu, PR China}

\footnotetext{li-qian@mail.bnu.edu.cn (Qian Li), yezhuan815@126.com (Zhuan Ye)}

\bigskip

{\bf Abstract:}~~%
We investigate the global regularity of the two-dimensional incompressible magnetohydrodynamic equations with horizontal dissipation and horizontal magnetic diffusion on \(\mathbb R^2\). In this partially dissipative setting, the absence of vertical diffusion makes it challenging to obtain uniform control of the full \(H^1\)-norm of the solution. We establish the global existence and uniqueness of strong solutions for arbitrary divergence-free initial data in \(H^1(\mathbb R^2)\). The proof is based on the Els\"asser formulation and several anisotropic estimates for double Riesz transforms. In particular, we derive uniform bounds for the horizontal and vertical components, together with logarithmic moment estimates for the higher-order Lebesgue norms of the horizontal components. Combining these estimates with anisotropic interpolation inequalities and an Osgood-type argument, we obtain uniform \(H^1\) bounds on every finite time interval. These estimates also yield the time-integrability needed to establish global continuation. Our results demonstrate that the directional dissipation, together with the structural coupling between the velocity and magnetic fields, is sufficient to ensure global regularity. In particular, our result resolves the long-standing problem of establishing global regularity for large initial data in the two-dimensional MHD equations with horizontal dissipation and horizontal magnetic diffusion.



\section{Introduction}

We consider the two-dimensional (2D) incompressible magnetohydrodynamic
(MHD) equations on $\mathbb R^2$ with dissipation and magnetic diffusion
acting only in the horizontal direction:
\begin{equation}\label{MHD}
\left\{
\begin{aligned}
&\partial_t u+(u\cdot\nabla)u-\partial_{xx}u+\nabla p
       =(b\cdot\nabla)b,\\
&\partial_t b+(u\cdot\nabla)b-\partial_{xx}b
       =(b\cdot\nabla)u,\\
&\nabla\cdot u=0,\qquad \nabla\cdot b=0,\\
&u(x,y,0)=u_0(x,y),\qquad
 b(x,y,0)=b_0(x,y),
\end{aligned}
\right.
\end{equation}
where $u=(u_1,u_2)$ is the velocity field, $b=(b_1,b_2)$ is the
magnetic field, and $p$ is the scalar pressure.
The MHD equations describe the interaction between the motion of an
electrically conducting fluid and the magnetic field coupled to it.
They arise in a variety of physical settings, including geophysics,
astrophysics, and plasma physics; see, for example, \cite{ST,WuSurvey}.
In many applications, dissipation and diffusion are anisotropic, in
the sense that different spatial directions contribute unequally to
the regularizing effects. This motivates the study of MHD systems
with partial or directional dissipation. In particular, under
suitable physical regimes and rescalings, vertical viscosity and
vertical magnetic diffusion may be much weaker than their horizontal
counterparts; see, for example, \cite{CheminDG00,CheminDG06}.

The global regularity problem for the 2D MHD equations has received
considerable attention. For the fully dissipative system, global
regularity is well understood; see Sermange and Temam \cite{ST}.
In contrast, the corresponding inviscid problem remains largely open.
Between these two regimes, a substantial body of work has been devoted to the well-posedness, regularity, and stability of MHD systems with various types of dissipation. We refer to \cite{CheminMRR,DLWIMRN,Feffermanmrrad,LTYAD,LZDCDS,LXZJDE,RWXZJFA,WEZAPD,ZZJMP} for results on partial dissipation, \cite{CW,CRW,DLWIMRN,DZhou,BLWSIAM,PZ} for mixed dissipation, and \cite{CWY,DYYZNNDE,FMMNZ,TYZJDE,YeJEE,YZNARWA} for fractional dissipation. We emphasize that the above references are by no means exhaustive,
and only a selection of representative works is included.
These results show that the coupling between the velocity and
magnetic fields, together with the divergence-free constraints and
suitable anisotropic estimates, can compensate for the absence of
some dissipative directions.

The two-dimensional anisotropic setting is particularly delicate when dissipation acts in only one coordinate direction. In this case, the available dissipation does not directly control all first-order spatial derivatives, and the standard isotropic \(H^1\) energy method cannot be closed by a straightforward application of the usual Sobolev inequalities. The main challenge is therefore to exploit the divergence-free structure and the coupling between the velocity and magnetic fields while retaining control of derivatives in the nondissipative direction.

For the system \eqref{MHD} on \(\mathbb R^2\), Cao, Regmi, and Wu \cite{CRW} established global a priori bounds and regularity criteria, but their results did not establish global regularity for general large initial data. On \(\mathbb T\times\mathbb R\), Paicu and Zhu \cite{PZ} proved global regularity for small initial data, relying on the Poincar\'e inequality in the periodic direction. More recently, Wu, Yan, Zhu, and Zhu \cite{WYZZ} established global nonlinear \(H^2\)-stability
for small perturbations of a background magnetic field
on \(\mathbb R^2\).

The system considered here is closely related to the one studied
by Cao, Regmi, and Wu \cite{CRW}, who considered the same horizontal
dissipation and horizontal magnetic diffusion. Their work established
important a priori estimates and conditional global regularity
criteria. In particular, their $H^1$ and $H^2$ estimates rely on the
additional assumption
\[
\int_0^T\left(
\|u_1(t)\|_{L^\infty}^2+
\|b_1(t)\|_{L^\infty}^2
\right)\,\mathrm dt<\infty.
\]
They also claimed in \cite[Theorem 1.2]{CRW} that the horizontal
components enjoy global $L^{2r}$-bounds with growth of order
$\sqrt{r\log r}$ as $r$ becomes large.

We point out a gap in the proof of
\cite[Theorem 1.2]{CRW}, concerning the uniformity
of the pressure estimates with respect to the
fractional Sobolev exponent. In the proof of
\cite[Theorem 3.1]{CRW}, the estimate for the
fractional derivative of the pressure is obtained
in the form
\[
\|\Lambda^s p(t)\|_{L^2}
\leq
C\|w_1(t)\|_{L^{2/(1-s)}}
\|\partial_x w(t)\|_{L^2},
\qquad 0<s<1.
\]
Consequently, a pressure estimate uniform as
$s\to1^-$ requires uniform control of the
$L^{2/(1-s)}$-norms of the horizontal components.
However, the horizontal component estimates
established earlier in \cite{CRW} depend on the
Lebesgue exponent and do not provide such a
uniform bound. In particular, the estimate in
\cite[Theorem 2.1]{CRW} does not yield uniform
control as the exponent tends to infinity.

In the proof of \cite[Theorem 1.2]{CRW}, the
fractional Sobolev exponent is selected depending
on $r$, with $s=s(r)\to1^-$ as $r\to\infty$.
Thus, the argument requires a pressure estimate
of the form
\[
\sup_{r\geq r_0}
\int_0^T
\|p(t)\|_{H^{s(r)}(\mathbb R^2)}^2\,\mathrm dt
<\infty,
\]
with a constant independent of $r$. Such
uniformity is not justified by the estimates
provided in \cite{CRW}. Therefore, the pressure
estimates in that paper do not suffice to justify
the passage to the claimed $\sqrt{r\log r}$ growth.

We emphasize that this observation concerns a
gap in the proof and does not imply that the
asserted estimate is false. In the present paper,
we establish the horizontal component estimates
independently through a different approach based
on anisotropic estimates and a logarithmic
recursion for higher-order Lebesgue norms.

Despite these advances, the global regularity problem for
general large initial data in the whole-space setting
$\mathbb R^2$ has remained unresolved. The present work
addresses this problem by establishing the global
existence and uniqueness of strong solutions for arbitrary
divergence-free initial data in $H^1(\mathbb R^2)$.

\begin{theorem}\label{Thm1}
Let $(u_0,b_0)\in H^1(\mathbb R^2)\times H^1(\mathbb R^2)$ satisfy
$\nabla\cdot u_0=\nabla\cdot b_0=0$. Then the system \eqref{MHD}
admits a unique global solution such that, for every $T>0$,
\[
u,b\in C([0,T];H^1(\mathbb R^2)),\qquad
\partial_xu,\ \partial_xb\in L^2(0,T;H^1(\mathbb R^2)).
\]
\end{theorem}

\begin{remark}\rm
We also establish the propagation of higher regularity.
More precisely, for any $s>1$, if
$(u_0,b_0)\in H^s(\mathbb R^2)\times H^s(\mathbb R^2)$,
then the corresponding solution preserves its
$H^s$-regularity on every finite time interval
(see Appendix \ref{AppendixA} for the details).
\end{remark}

\begin{remark}\rm
By symmetry, the same global regularity result holds for the
2D MHD equations with vertical dissipation and vertical magnetic
diffusion:
\begin{equation*}
\left\{
\begin{aligned}
&\partial_tu+(u\cdot\nabla)u-\partial_{yy}u+\nabla p
       =(b\cdot\nabla)b,\\
&\partial_tb+(u\cdot\nabla)b-\partial_{yy}b
       =(b\cdot\nabla)u,\\
&\nabla\cdot u=0,\qquad \nabla\cdot b=0,\\
&u(x,y,0)=u_0(x,y),\qquad
 b(x,y,0)=b_0(x,y).
\end{aligned}
\right.
\end{equation*}
\end{remark}

We next describe the main difficulties and the principal ideas
behind the proof of Theorem~\ref{Thm1}. The key point is to derive
the time-integrability condition on the horizontal components that
was assumed in the conditional estimates of \cite{CRW}, rather
than impose it as an additional hypothesis. To achieve this, we
work with the Els\"asser variables and exploit the anisotropic
structure of the equations together with the divergence-free
constraints.

A first ingredient is a collection of anisotropic estimates for
the double Riesz transforms. In particular, we establish the
$L^2$ and $L^4$ estimates needed to control the nonlocal pressure
terms. We then derive uniform $L^q$ estimates for the horizontal
components of the Els\"asser variables and uniform $L^m$ estimates
for their vertical components. The latter bounds use the
divergence-free condition and anisotropic interpolation inequalities.
Combining these componentwise estimates yields improved integrability
bounds for the pressure, which are subsequently used in deriving
higher-order moment estimates.

The central new ingredient is a logarithmic recursion for the
higher-order moments of the horizontal components. More precisely,
we obtain a differential inequality of the form (see Proposition \ref{prsvs4} for details)
\[
\partial_t M(r,t)
\leq CrD(t)^2M(\log r,t),
\]
where $M(r,t)$ denotes the relevant $L^{2r}$-moment of the
horizontal components of the Els\"asser variables. We exploit this
recursive structure by constructing an auxiliary function $\Phi$
such that
\[
\Phi(r)=r\Phi(\log r)
\]
for sufficiently large $r$, and prove that
\[
M(r,t)\leq C_T\Phi(r),
\qquad r\geq2,\quad 0\leq t\leq T.
\]
The function $\Phi$ is chosen so that
\[
\int_2^\infty\frac{\mathrm dr}{\Phi(r)}=\infty.
\]
This divergence is the key Osgood-type condition that allows us
to close the $H^1$
estimate.

The logarithmic moment bounds, together with an anisotropic
interpolation inequality, yield control of the $L^\infty$-norms
of the horizontal components in terms of the moment bounds and
the energy quantities. Substituting these estimates into the
differential inequality for the $H^1$ norm gives an Osgood-type
inequality and hence a uniform $H^1$ bound on every finite time
interval. Furthermore, by fixing the moment exponent appropriately,
we obtain
\[
\int_0^T\left(
\|u_1(t)\|_{L^\infty}^2+
\|b_1(t)\|_{L^\infty}^2
\right)\,\mathrm dt<\infty.
\]
Thus, based on the local existence and continuation criterion (see
Lemma \ref{lem:local-existence} below), we conclude that the
strong solution can be continued to any finite time.
This establishes the global existence asserted in Theorem~\ref{Thm1}.

Finally, uniqueness follows from a difference energy estimate
for two strong solutions. The divergence-free conditions and
anisotropic trilinear estimates allow us to control the nonlinear
terms using only the horizontal dissipation. We thus complete the proof of Theorem~\ref{Thm1}.\\

The rest of the paper is organized as follows. In
Section~\ref{se:preliminaries}, we establish the anisotropic
$L^2$ and $L^4$ estimates for double Riesz transforms. In
Section~\ref{sec:moment}, we derive the basic pressure estimates,
establish the uniform Lebesgue bounds for the horizontal and
vertical components, obtain the logarithmic moment recursion,
and prove the fractional Sobolev estimates for the pressure.
We then combine these estimates with an Osgood-type argument
and the continuation criterion to complete the proof of Theorem~\ref{Thm1}.
In Appendix \ref{AppendixA}, we establish the propagation of higher Sobolev regularity.

\section{Preliminaries}\label{se:preliminaries}

In this section, we establish the anisotropic estimates for double Riesz transforms, which play a key role in proving our main results. Throughout this paper, $C$ denotes a universal constant, while $C_{0}(t)$ denotes a positive continuous function depending on the initial data and time $t$, which may vary from line to line.
We use the notation $C_{\alpha_{1},\cdot\cdot\cdot,\alpha_{m}}$ to indicate a constant that depends only on the quantities $\alpha_{1},\cdot\cdot\cdot,\alpha_{m}$.

 \begin{lemma}[An anisotropic $L^2$-estimate for double Riesz transforms]
Let $R_1$ and $R_2$ denote the Riesz transforms
on $\mathbb R^2$. Then, for $j=1,2$, we have
\begin{equation}\label{sdhhyu001}
\|R_1R_jF\|_{L^2(\mathbb R^2)}
\leq
C \|\Lambda_x^{1/2}F\|_{L_y^1L_x^2},
\end{equation}
where $\Lambda_x=(-\partial_x^2)^{1/2}$ and $C>0$ is
an absolute constant.
\end{lemma}

\begin{proof}
We use the Fourier transform in both spatial variables:
\[
\widehat F(\xi,\zeta)
=
\int_{\mathbb R^2}
e^{-i(x\xi+y\zeta)}F(x,y)\,dx\,dy,
\]
where $\xi$ and $\zeta$ are the Fourier variables corresponding
to $x$ and $y$, respectively.
Recall that the Fourier symbols of the Riesz transforms are
\[
\widehat{R_1F}(\xi,\zeta)
=
 i\frac{\xi}{(\xi^2+\zeta^2)^{1/2}}
\widehat F(\xi,\zeta),\quad
\widehat{R_2F}(\xi,\zeta)
=
 i\frac{\zeta}{(\xi^2+\zeta^2)^{1/2}}
\widehat F(\xi,\zeta).
\]
Consequently, the Fourier multiplier of $R_1R_j$ reads
\[
\widehat{R_1R_jF}(\xi,\zeta)
=
-\frac{\xi\xi_j}{\xi^2+\zeta^2}
\widehat F(\xi,\zeta),\qquad
\xi_1=\xi,\qquad \xi_2=\zeta.
\]
In light of Plancherel's theorem, we obtain
\begin{align}\label{usyy011}
\|R_1R_jF\|_{L^2}^2
&=
C\int_{\mathbb R^2}
\frac{\xi^2\xi_j^2}{(\xi^2+\zeta^2)^2}
|\widehat F(\xi,\zeta)|^2
\,d\xi\,d\zeta.
\end{align}
Next, we estimate the two cases $j=1$ and $j=2$ separately.
Regarding $j=1$, using the change of variables
$\zeta=|\xi|s$, we conclude
\begin{align}\label{usyy012}
\int_{\mathbb R}
\frac{\xi^4}{(\xi^2+\zeta^2)^2}\,d\zeta
&=
\int_{\mathbb R}
\frac{\xi^4}{(\xi^2+|\xi|^2s^2)^2}
|\xi|\,ds=
|\xi|\int_{\mathbb R}
\frac{1}{(1+s^2)^2}\,ds=
\frac{\pi}{2}|\xi|.
\end{align}
Similarly, for $j=2$, we have
\begin{align}\label{usyy013}
\int_{\mathbb R}
\frac{\xi^2\zeta^2}{(\xi^2+\zeta^2)^2}\,d\zeta
=
|\xi|\int_{\mathbb R}
\frac{s^2}{(1+s^2)^2}\,ds
=
\frac{\pi}{2}|\xi|.
\end{align}
Now we introduce the partial Fourier transform with respect
to the horizontal variable
\[
\mathcal F_xF(\xi,y)
=
\int_{\mathbb R}e^{-ix\xi}F(x,y)\,dx.
\]
Taking the Fourier transform in the $y$-variable, we have
\[
\widehat F(\xi,\zeta)
=
\int_{\mathbb R}
e^{-iy\zeta}\mathcal F_xF(\xi,y)\,dy,
\]
which implies
\begin{equation}\label{usyy014}
|\widehat F(\xi,\zeta)|
\leq
\int_{\mathbb R}
|\mathcal F_xF(\xi,y)|\,dy.
\end{equation}
Combining \eqref{usyy011},
\eqref{usyy012}, \eqref{usyy013} and
\eqref{usyy014}, we obtain
\begin{align}\label{usyy015}
\|R_1R_jF\|_{L^2}^2
&\leq
C\int_{\mathbb R}
\int_{\mathbb R}
\frac{\xi^2\xi_j^2}{(\xi^2+\zeta^2)^2}
\left(
\int_{\mathbb R}
|\mathcal F_xF(\xi,y)|\,dy
\right)^2
d\zeta\,d\xi
\nonumber\\
&=C\int_{\mathbb R}\left(
\int_{\mathbb R}
|\mathcal F_xF(\xi,y)|\,dy
\right)^2
\int_{\mathbb R}
\frac{\xi^2\xi_j^2}{(\xi^2+\zeta^2)^2}
d\zeta\,d\xi
\nonumber\\
&
\leq
C\int_{\mathbb R}
|\xi|
\left(
\int_{\mathbb R}
|\mathcal F_xF(\xi,y)|\,dy
\right)^2d\xi.
\end{align}
Let us estimate the right-hand side of \eqref{usyy015}. Notice that
\[
|\xi|^{1/2}
\int_{\mathbb R}|\mathcal F_xF(\xi,y)|\,dy
=
\int_{\mathbb R}
|\xi|^{1/2}|\mathcal F_xF(\xi,y)|\,dy.
\]
Hence, by Minkowski's integral inequality,
\begin{align}\label{usyy016}
 \left(
\int_{\mathbb R}
|\xi|
\left(
\int_{\mathbb R}
|\mathcal F_xF(\xi,y)|\,dy
\right)^2d\xi
\right)^{1/2}
& =
\left\|
\int_{\mathbb R}
|\xi|^{1/2}
|\mathcal F_xF(\xi,y)|\,dy
\right\|_{L_\xi^2}\nonumber
 \\
& \leq
\int_{\mathbb R}
\left\|
|\xi|^{1/2}
\mathcal F_xF(\xi,y)
\right\|_{L_\xi^2}
\,dy.
\end{align}
Thanks to Plancherel's theorem in the $x$-variable, one has
\[
\left\|
|\xi|^{1/2}\mathcal F_xF(\xi,y)
\right\|_{L_\xi^2}
=
C\|\Lambda_x^{1/2}F(\cdot,y)\|_{L_x^2}.
\]
It follows from \eqref{usyy015} and
\eqref{usyy016} that
\[
\|R_1R_jF\|_{L^2}
\leq
C\int_{\mathbb R}
\|\Lambda_x^{1/2}F(\cdot,y)\|_{L_x^2}\,dy,
\qquad j=1,2.
\]
This completes the proof of the lemma.
\end{proof}

\begin{lemma}[Anisotropic $L^4$ estimate for double Riesz transforms]
Let $R_1$ and $R_2$ denote the Riesz transforms
on $\mathbb R^2$. Then, for $j=1,2$, we have
\begin{equation}\label{usyy028}
\|R_1R_jF\|_{L^4(\mathbb R^2)}
\leq
C\|\partial_xF\|_{L_y^1L_x^2},
\end{equation}
where $C>0$ is an absolute constant.
\end{lemma}

\begin{proof}
We set
\[
g=\partial_xF,
\]
then we have
\[
\widehat{R_1R_jF}(\xi,\zeta)
=
\frac{i\xi_j}{\xi^2+\zeta^2}\widehat g(\xi,\zeta),
\qquad j=1,2.
\]
Thus, it suffices to prove that the operator $T_j$ defined by
\begin{equation}
\widehat{T_jg}(\xi,\zeta)\nonumber
=
\frac{i\xi_j}{\xi^2+\zeta^2}\widehat g(\xi,\zeta),
\end{equation}
satisfies
\begin{equation} \label{usyy029}
\|T_jg\|_{L^4(\mathbb R^2)}
\leq
C\|g\|_{L_y^1L_x^2}.
\end{equation}

To this end, we first establish an auxiliary estimate. For
$h\in L^2(\mathbb R)$, we define $U_h$ by its Fourier transform
in the $x$-variable
\begin{equation*}
\widehat{U_h}(\xi,z)
=
e^{-|\xi||z|}\widehat h(\xi).
\end{equation*}
We claim that
\begin{equation}\label{usyy030}
\|U_h\|_{L^4(\mathbb R^2)}
\leq C\|h\|_{L^2(\mathbb R)}.
\end{equation}
Indeed, notice that
\[
\int_{\mathbb R}e^{-|\xi||z|}e^{-i\zeta z}\,\mathrm dz
=
\frac{2|\xi|}{\xi^2+\zeta^2},\quad \xi\neq0,
\]
we obtain
\[
\widehat{U_h}(\xi,\zeta)
=
\frac{2|\xi|}{\xi^2+\zeta^2}\widehat h(\xi).
\]
Consequently, it follows from Plancherel's theorem that
\begin{align*}
\|U_h\|_{\dot H^{1/2}(\mathbb R^2)}^2
&=
C\int_{\mathbb R^2}
(\xi^2+\eta^2)^{1/2}
|\widehat{U_h}(\xi,\eta)|^2
\,\mathrm d\xi\,\mathrm d\eta\\
&=
C\int_{\mathbb R}
|\widehat h(\xi)|^2
\left(
4|\xi|^2
\int_{\mathbb R}
\frac{\mathrm d\eta}
{(\xi^2+\eta^2)^{3/2}}
\right)\mathrm d\xi.
\end{align*}
For $\xi\neq0$, a direct calculation gives
\[
\int_{\mathbb R}
\frac{\mathrm d\eta}
{(\xi^2+\eta^2)^{3/2}}
=
\frac{2}{|\xi|^2}.
\]
We thus get
\[
\|U_h\|_{\dot H^{1/2}(\mathbb R^2)}^2
\leq C\int_{\mathbb R}|\widehat h(\xi)|^2\,\mathrm d\xi
\leq C\|h\|_{L^2(\mathbb R)}^2.
\]
This estimate, together with the embedding $\dot H^{1/2}(\mathbb R^2)
\hookrightarrow L^4(\mathbb R^2)$ yields \eqref{usyy030}.

Now we are ready to prove \eqref{usyy029}. For each fixed
$s\in\mathbb R$, let
\[
g_s(x,y)=h(x)\delta_s(y),
\]
where $h\in L^2(\mathbb R)$ and $\delta_s$ denotes the
Dirac mass at $y=s$. We calculate $T_jg_s$ explicitly.

For \(j=1\), recalling that
\begin{align}
\widehat{g_s}(\xi,\zeta)
=\widehat h(\xi)e^{-i\zeta s},\nonumber
\end{align}
we first compute the inverse Fourier transform in the
\(\zeta\)-variable. Using the standard inverse Fourier transform formula
\begin{align}\label{asdq268}
\mathcal F_\zeta^{-1}
\left(\frac{1}{\xi^2+\zeta^2}\right)(z)
=
\frac{1}{2|\xi|}e^{-|\xi||z|},
\qquad \xi\neq0,
\end{align}
and the translation property of the Fourier transform, we have
\[
\begin{aligned}
 \mathcal F_\zeta^{-1}
\left(
\frac{e^{-i\zeta s}}{\xi^2+\zeta^2}
\right)(y)
  =
\frac{1}{2\pi}
\int_{\mathbb R}
\frac{e^{i\zeta(y-s)}}{\xi^2+\zeta^2}
\,\mathrm d\zeta  =
\frac{1}{2|\xi|}
e^{-|\xi||y-s|}.
\end{aligned}
\]
Consequently, one gets
\[
\begin{aligned}
 \mathcal F_\zeta^{-1}
\left(
\frac{i\xi}{\xi^2+\zeta^2}
e^{-i\zeta s}
\right)(y)
 =
\frac{i\xi}{2|\xi|}
e^{-|\xi||y-s|}  =
\frac{i}{2}\operatorname{sgn}(\xi)
e^{-|\xi||y-s|}.
\end{aligned}
\]
It follows that
\[
\begin{aligned}
T_1g_s(x,y)
&=
\frac12\mathcal F_x^{-1}
\left[
i\operatorname{sgn}(\xi)
e^{-|\xi||y-s|}
\widehat h(\xi)
\right].
\end{aligned}
\]
We recall that $R_x$ is the one-dimensional Riesz transform, whose
Fourier multiplier is $i\operatorname{sgn}(\xi)$. Therefore, we obtain
\[
\widehat{R_xh}(\xi)
=
i\operatorname{sgn}(\xi)\widehat h(\xi).
\]
By the definition of \(U_h\),
\[
\widehat{U_{R_xh}}(\xi,z)
=
e^{-|\xi||z|}
\widehat{R_xh}(\xi).
\]
We therefore conclude that
\[
\begin{aligned}
T_1g_s(x,y)
 =
\frac12\mathcal F_x^{-1}
\left[
e^{-|\xi||y-s|}
\widehat{R_xh}(\xi)
\right] =
\frac12 U_{R_xh}(x,y-s).
\end{aligned}
\]
Since $R_x$ is bounded on $L^2(\mathbb R)$, we obtain
from \eqref{usyy030} that
\begin{equation}\label{usyy031}
\|T_1g_s\|_{L^4(\mathbb R^2)}
\leq C\|R_xh\|_{L^2(\mathbb R)}
\leq C\|h\|_{L^2(\mathbb R)}.
\end{equation}

For \(j=2\), we proceed similarly. Using \eqref{asdq268}, we get by the differentiation property of the inverse Fourier transform
\[
\begin{aligned}
 \mathcal F_\zeta^{-1}
\left(\frac{i\zeta}{\xi^2+\zeta^2}\right)(z)
& =
\frac{\mathrm d}{\mathrm dz}
\mathcal F_\zeta^{-1}
\left(\frac{1}{\xi^2+\zeta^2}\right)(z)\\
& =
\frac{\mathrm d}{\mathrm dz}
\left(\frac{1}{2|\xi|}e^{-|\xi||z|}\right)\\
& =
-\frac12\operatorname{sgn}(z)e^{-|\xi||z|}.
\end{aligned}
\]
Consequently, by the translation property of the Fourier transform,
\[
\begin{aligned}
 \mathcal F_\zeta^{-1}
\left(
\frac{i\zeta}{\xi^2+\zeta^2}e^{-i\zeta s}
\right)(y)
& =
\mathcal F_\zeta^{-1}
\left(\frac{i\zeta}{\xi^2+\zeta^2}\right)(y-s)\\
& =
-\frac12\operatorname{sgn}(y-s)
e^{-|\xi||y-s|}.
\end{aligned}
\]
It follows that
\[
\begin{aligned}
T_2g_s(x,y)
&=
\mathcal F_x^{-1}
\left[
\widehat h(\xi)
\mathcal F_\zeta^{-1}
\left(
\frac{i\zeta}{\xi^2+\zeta^2}
e^{-i\zeta s}
\right)(y)
\right]\\
&=
-\frac12\operatorname{sgn}(y-s)
\mathcal F_x^{-1}
\left[
e^{-|\xi||y-s|}\widehat h(\xi)
\right]\\
&=
-\frac12\operatorname{sgn}(y-s)
U_h(x,y-s).
\end{aligned}
\]
Thus, we obtain
\[
T_2g_s(x,y)
=
-\frac12\operatorname{sgn}(y-s)U_h(x,y-s).
\]
Since multiplication by $\operatorname{sgn}(y-s)$ does not
change the $L^4$ norm, \eqref{usyy030} gives
\begin{equation}\label{usyy032}
\|T_2g_s\|_{L^4(\mathbb R^2)}
\leq C\|h\|_{L^2(\mathbb R)}.
\end{equation}
Combining \eqref{usyy031} and \eqref{usyy032}, we have for both $j=1,2$ that
\begin{equation}\label{usyy033}
\|T_j(h\delta_s)\|_{L^4(\mathbb R^2)}
\leq C\|h\|_{L^2(\mathbb R)},
\end{equation}
where the constant is independent of $s$.

Finally, for a sufficiently regular function $g$, we write
\[
g(x,y)=\int_{\mathbb R}g(x,s)\delta_s(y)\,\mathrm ds.
\]
By the linearity of $T_j$, Minkowski's integral inequality,
and \eqref{usyy033}, we obtain
\begin{align*}
\|T_jg\|_{L^4(\mathbb R^2)}
&\leq
\int_{\mathbb R}
\|T_j(g(\cdot,s)\delta_s)\|_{L^4(\mathbb R^2)}
\,\mathrm ds\\
&\leq
C\int_{\mathbb R}
\|g(\cdot,s)\|_{L^2(\mathbb R)}
\,\mathrm ds\\
&=
C\|g\|_{L_y^1L_x^2}.
\end{align*}
The estimate extends to all $g\in L_y^1L_x^2$ by density.
We thus conclude that \eqref{usyy029} holds and complete the proof of the lemma.
\end{proof}

\section{A priori estimates}\label{sec:moment}

We first recall the local existence result and the
continuation criterion.
\begin{lemma}[Local existence and continuation criterion]
\label{lem:local-existence}
Let $(u_0,b_0)\in H^1(\mathbb R^2)\times
H^1(\mathbb R^2)$ satisfy $\operatorname{div}u_0=\operatorname{div}b_0=0$.
Then there exists a positive time $T_0=T_0\bigl(\|u_0\|_{H^1}+\|b_0\|_{H^1}\bigr)>0$
such that the Cauchy problem \eqref{MHD} admits a unique
strong solution $(u,b)$ on $[0,T_0]$ satisfying
\[
u,b\in C([0,T_0];H^1(\mathbb R^2)),\qquad
\partial_xu,\ \partial_xb
\in L^2(0,T_0;H^1(\mathbb R^2)).
\]
Finally, let $[0,T^*)$ be the maximal interval of existence
of the strong solution. If $T^*<\infty$ and
\begin{align*}
\int_0^{T^*}
\left(
\|u_1(t)\|_{L^\infty(\mathbb R^2)}^2
+
\|b_1(t)\|_{L^\infty(\mathbb R^2)}^2
\right)\,\mathrm dt<\infty,
\end{align*}
then the solution can be extended beyond $T^*$, which contradicts the maximality of $T^*$.
\end{lemma}

\begin{proof}
We first construct a Fourier-truncated approximate system. To this end, let $J_N$ be the Fourier projection defined by
\[
\widehat{J_N f}(\xi)
=\mathbf{1}_{\{|\xi|\leq N\}}\widehat f(\xi),
\qquad N\geq 1,
\]
and let $\mathbb P$ denote the Leray projection onto divergence-free
vector fields. We consider the following Fourier-truncated system
\begin{equation}\label{approx-system}
\left\{
\begin{aligned}
&\partial_t u_N
+J_N\mathbb P\big(
u_N\cdot\nabla u_N-b_N\cdot\nabla b_N
\big)
=\partial_x^2u_N,\\
&\partial_t b_N
+J_N\big(
u_N\cdot\nabla b_N-b_N\cdot\nabla u_N
\big)
=\partial_x^2b_N,\\
&\operatorname{div}u_N
=\operatorname{div}b_N=0,\\
&(u_N,b_N)|_{t=0}
=(J_Nu_0,J_Nb_0).
\end{aligned}
\right.
\end{equation}
The corresponding vector field is locally Lipschitz on the
Fourier-truncated $H^1$ space. Thus, the standard local existence
theory for ordinary differential equations in Banach spaces yields
a local solution $(u_N,b_N)$ to \eqref{approx-system}.
Taking the $L^2$ inner products of the first and second
equations in \eqref{approx-system} with $-\Delta u_N$
and $-\Delta b_N$, respectively, and combining the
resulting identities with the basic $L^2$ energy identity,
we obtain
\begin{align} \label{asfbhy11}
& \frac{1}{2}\frac{d}{dt}(\|u_N(t)\|_{H^{1}}^{2}+\| b_N(t)\|_{H^{1}}^{2})+\|\partial_{x}u_N\|_{H^{1}}^{2}+\|\partial_{x} b_N\|_{H^{1}}^{2}\nonumber\\
&=-\int_{\mathbb R^2}(b_N\cdot \nabla )b_N\cdot \Delta u_N\,\mathrm dx\,\mathrm dy
-\int_{\mathbb R^2}(b_N\cdot \nabla )u_N\cdot \Delta b_N\,\mathrm dx\,\mathrm dy\nonumber\\&\quad+\int_{\mathbb R^2}(u_N\cdot \nabla )b_N\cdot \Delta b_N\,\mathrm dx\,\mathrm dy\triangleq A_N,
\end{align}
where we have used the following two identities
\begin{align*}
\frac{1}{2}\frac{d}{dt}(\|u_N(t)\|_{L^{2}}^{2}+\| b_N(t)\|_{L^{2}}^{2})+\|\partial_{x} u_N\|_{L^{2}}^{2}+\|\partial_{x} b_N\|_{L^{2}}^{2}=0,\qquad \int_{\mathbb R^2}(u_N\cdot \nabla )u_N\cdot \Delta u_N\,\mathrm dx\,\mathrm dy=0.
\end{align*}
For simplicity, we use the notation $\partial_{1}=\partial_{x}$ and $\partial_{2}=\partial_{y}$. We also adopt the Einstein summation
convention over repeated indices.
Using the divergence-free conditions
$\partial_1u_{N,1}+\partial_2u_{N,2}=0$ and
$\partial_1b_{N,1}+\partial_2b_{N,2}=0$, we derive
\begin{align*}
A_{N}&=-\int_{\mathbb R^2}b_{N,i}\partial_{i}b_{N,j}\partial_{l}^{2}u_{N,j}\,\mathrm dx\,\mathrm dy
-\int_{\mathbb R^2}b_{N,i}\partial_{i}u_{N,j}\partial_{l}^{2}b_{N,j}\,\mathrm dx\,\mathrm dy+\int_{\mathbb R^2}u_{N,i}\partial_{i}b_{N,j}\partial_{l}^{2}b_{N,j}\,\mathrm dx\,\mathrm dy\\ &=\int_{\mathbb R^2}\partial_{l}b_{N,i}\partial_{i}b_{N,j}\partial_{l}u_{N,j}\,\mathrm dx\,\mathrm dy+\int_{\mathbb R^2}\partial_{l}b_{N,i}\partial_{i}u_{N,j}\partial_{l}b_{N,j}\,\mathrm dx\,\mathrm dy+\int_{\mathbb R^2}b_{N,i}\partial_{i}\partial_{l}b_{N,j}\partial_{l}u_{N,j}\,\mathrm dx\,\mathrm dy
\\&\quad+\int_{\mathbb R^2}b_{N,i}\partial_{i}\partial_{l}u_{N,j}\partial_{l}b_{N,j}\,\mathrm dx\,\mathrm dy-\int_{\mathbb R^2}\partial_{l}u_{N,i}\partial_{i}b_{N,j}\partial_{l}b_{N,j}\,\mathrm dx\,\mathrm dy-\int_{\mathbb R^2}u_{N,i}\partial_{i}\partial_{l}b_{N,j}\partial_{l}b_{N,j}\,\mathrm dx\,\mathrm dy
\\ &=\int_{\mathbb R^2}\partial_{l}b_{N,i}\partial_{i}b_{N,j}\partial_{l}u_{N,j}\,\mathrm dx\,\mathrm dy+\int_{\mathbb R^2}\partial_{l}b_{N,i}\partial_{i}u_{N,j}\partial_{l}b_{N,j}\,\mathrm dx\,\mathrm dy-\int_{\mathbb R^2}\partial_{l}u_{N,i}\partial_{i}b_{N,j}\partial_{l}b_{N,j}\,\mathrm dx\,\mathrm dy
\\ &=2\int_{\mathbb R^2}
\partial_1u_{N,1}
\left[
(\partial_2b_{N,1})^2-(\partial_1b_{N,2})^2
\right]\,\mathrm dx\,\mathrm dy\\&\quad+2\int_{\mathbb R^2}
\partial_1b_{N,1}
(\partial_1b_{N,2}-\partial_2b_{N,1})
(\partial_2u_{N,1}+\partial_1u_{N,2})
\,\mathrm dx\,\mathrm dy\\ & \triangleq A_{N,1}+A_{N,2},
\end{align*}
where we have used the identities
\[\int_{\mathbb R^2}b_{N,i}\partial_{i}\partial_{l}b_{N,j}\partial_{l}u_{N,j}\,\mathrm dx\,\mathrm dy
+\int_{\mathbb R^2}b_{N,i}\partial_{i}\partial_{l}u_{N,j}\partial_{l}b_{N,j}\,\mathrm dx\,\mathrm dy=0,\quad \int_{\mathbb R^2}u_{N,i}\partial_{i}\partial_{l}b_{N,j}\partial_{l}b_{N,j}\,\mathrm dx\,\mathrm dy=0.\]
Integrating by parts, it is clear that
\begin{align*}
\left|A_{N,1}\right|&=4\left|\int_{\mathbb R^2}u_{N,1}(\partial_{2}b_{N,1}\partial_{1}\partial_{2}b_{N,1}
-\partial_{1}b_{N,2}
\partial_{1}\partial_{1}b_{N,2})\,\mathrm dx\,\mathrm dy\right|\\
&\leq C\|u_{N,1}\|_{L^{\infty}}\| b_{N}\|_{H^{1}}\|\partial_{x}b_{N}\|_{H^{1}}
\\
&\leq \frac{1}{4}\|\partial_{x}b_{N}\|_{H^{1}}^{2}+C\|u_{N,1}\|_{L^{\infty}}^{2}\| b_{N}\|_{H^{1}}^{2},
\end{align*}
\begin{align*}
\left|A_{N,2}\right|&= 2\Big|\int_{\mathbb R^2}
b_{N,1}
(\partial_1\partial_1b_{N,2}-\partial_1\partial_2b_{N,1})
(\partial_2u_{N,1}+\partial_1u_{N,2})
\,\mathrm dx\,\mathrm dy \\&\quad+\int_{\mathbb R^2}
 b_{N,1}
(\partial_1b_{N,2}-\partial_2b_{N,1})
(\partial_1\partial_2u_{N,1}+\partial_1\partial_1u_{N,2})
\,\mathrm dx\,\mathrm dy\Big|\\
&\leq C\|b_{N,1}\|_{L^{\infty}}(\| u_{N}\|_{H^{1}}\|\partial_{x}b_{N}\|_{H^{1}}+\| b_{N}\|_{H^{1}}\|\partial_{x}u_{N}\|_{H^{1}})
\\
&\leq \frac{1}{4}\|\partial_{x}u_{N}\|_{H^{1}}^{2}
+\frac{1}{4}\|\partial_{x}b_{N}\|_{H^{1}}^{2}+C\|b_{N,1}\|_{L^{\infty}}^{2}(\| u_{N}\|_{H^{1}}^{2}+\| b_{N}\|_{H^{1}}^{2}).
\end{align*}
Therefore, we conclude that
\begin{align*}
\left|A_{N}\right| \leq \frac{1}{2}\|\partial_{x}u_{N}\|_{H^{1}}^{2}
+\frac{1}{2}\|\partial_{x}b_{N}\|_{H^{1}}^{2}
+C(\|u_{N,1}\|_{L^{\infty}}^{2}+\|b_{N,1}\|_{L^{\infty}}^{2})(\| u_{N}\|_{H^{1}}^{2}+\| b_{N}\|_{H^{1}}^{2}),
\end{align*}
which along with \eqref{asfbhy11} yields
\begin{align} \label{asqxgh56}
&\frac{d}{dt}(\|u_{N}(t)\|_{H^{1}}^{2}+\| b_{N}(t)\|_{H^{1}}^{2})+\|\partial_{x}u_{N}\|_{H^{1}}^{2}+\|\partial_{x} b_{N}\|_{H^{1}}^{2} \nonumber\\&\leq C(\|u_{N,1}\|_{L^{\infty}}^{2}+\|b_{N,1}\|_{L^{\infty}}^{2})(\| u_{N}\|_{H^{1}}^{2}+\|b_{N}\|_{H^{1}}^{2}).
\end{align}
Let us recall the following two-dimensional anisotropic interpolation inequality
\begin{align}\label{asqxgh57}
 \|f\|_{L^{\infty}}
   \le C\|f\|_{H^{1}}^{3/4}
\|\partial_x f\|_{H^1}^{1/4}.
\end{align}
The above inequality \eqref{asqxgh57} follows from the
one-dimensional interpolation inequality. Indeed, we have
\begin{equation*}
\|f(\cdot,y)\|_{L_x^{\infty}}
\leq
C\|f(\cdot,y)\|_{L_x^{2}}^{1/2}\|\partial_xf(\cdot,y)\|_{L_x^{2}}^{1/2},
\end{equation*}
which, together with Minkowski's inequality, yields
\begin{align*}
\|f\|_{L^{\infty}}
&\leq
C\|f(x,y)\|_{L_{y}^{\infty}L_x^{2}}^{1/2}
\|\partial_xf(x,y)\|_{L_{y}^{\infty}L_x^{2}}^{1/2}\\&\leq
C\|f(x,y)\|_{L_x^{2}L_{y}^{\infty}}^{1/2}
\|\partial_xf(x,y)\|_{L_x^{2}L_{y}^{\infty}}^{1/2}\\&\leq
C\|f(x,y)\|_{L_x^{2}L_{y}^{2}}^{1/4}\|\partial_yf(x,y)\|_{L_x^{2}L_{y}^{2}}^{1/4}
\|\partial_xf(x,y)\|_{L_x^{2}L_{y}^{2}}^{1/4}
\|\partial_y\partial_xf(x,y)\|_{L_x^{2}L_{y}^{2}}^{1/4}
\\&\leq
C\|f\|_{L^{2}}^{1/4}\|\nabla f\|_{L^{2}}^{1/2}
\|\partial_xf\|_{H^{1}}^{1/4}\\&\leq
C\|f\|_{H^{1}}^{3/4}
\|\partial_xf\|_{H^{1}}^{1/4}.
\end{align*}
Now applying \eqref{asqxgh57}, we deduce from \eqref{asqxgh56} that
\begin{align}
&  \frac{d}{dt}(\|u_{N}(t)\|_{H^{1}}^{2}+\| b_{N}(t)\|_{H^{1}}^{2})+\|\partial_{x}u_{N}\|_{H^{1}}^{2}+\|\partial_{x} b_{N}\|_{H^{1}}^{2}\nonumber\\
&\leq C(\|\partial_{x}u_{N}\|_{H^{1}}^{2}+\|\partial_{x} b_{N}\|_{H^{1}}^{2})^{\frac{1}{4}}(\| u_{N}\|_{H^{1}}^{2}+\|b_{N}\|_{H^{1}}^{2})^{\frac{7}{4}}
\nonumber\\
&\leq
\frac{1}{2}(\|\partial_{x}u_{N}\|_{H^{1}}^{2}+\|\partial_{x} b_{N}\|_{H^{1}}^{2})
+C(\|u_{N}\|_{H^{1}}^{2}+\|b_{N}\|_{H^{1}}^{2})^{\frac{7}{3}},\nonumber
\end{align}
which yields
\begin{align}
  \frac{d}{dt}(\|u_{N}(t)\|_{H^{1}}^{2}+\| b_{N}(t)\|_{H^{1}}^{2}) \leq
 C(\|u_{N}\|_{H^{1}}^{2}+\|b_{N}\|_{H^{1}}^{2})^{\frac{7}{3}}.\nonumber
\end{align}
Solving this differential inequality, we obtain that there exist
$T_0>0$ and $C_0>0$, depending only on the initial $H^1$ norm
and independent of $N$, such that
\[
\sup_{0\leq t\leq T_0}(\|u_{N}(t)\|_{H^1}^2+\|b_{N}(t)\|_{H^1}^2)
+
\int_0^{T_0}
\left(
\|\partial_{x}u_{N}(t)\|_{H^1}^2
+\|\partial_{x}b_{N}(t)\|_{H^1}^2
\right)\,\mathrm dt
\leq C_{0},
\]
which implies that
\[
(u_N,b_N)\quad\text{is bounded in}\quad
L^\infty(0,T_0;H^1(\mathbb R^2)),
\]
\[
(\partial_xu_N,\partial_xb_N)\quad\text{is bounded in}\quad
L^2(0,T_0;H^1(\mathbb R^2)).
\]
Moreover, since $H^1(\mathbb R^2)\hookrightarrow L^4(\mathbb R^2)$,
the nonlinear terms are bounded in
$L^\infty(0,T_0;H^{-1}(\mathbb R^2))$.
The diffusion terms are bounded in
$L^2(0,T_0;L^2(\mathbb R^2))$.
It follows from \eqref{approx-system} that
\[
\partial_tu_N,\ \partial_tb_N
\quad\text{are bounded in}\quad
L^2(0,T_0;H^{-1}(\mathbb R^2)).
\]
By weak compactness, after passing to a subsequence, there exist
functions $u$ and $b$ such that
\[
(u_N,b_N)\rightharpoonup^*(u,b)
\quad\text{in}\quad
L^\infty(0,T_0;H^1(\mathbb R^2)),
\]
\[
(\partial_xu_N,\partial_xb_N)
\rightharpoonup
(\partial_xu,\partial_xb)
\quad\text{in}\quad
L^2(0,T_0;H^1(\mathbb R^2)).
\]
Furthermore, applying the Aubin--Lions compactness lemma
on bounded spatial domains and using a diagonal argument,
we may assume that
\[
(u_N,b_N)\longrightarrow(u,b)
\quad\text{strongly in}\quad
L^2(0,T_0;L^2_{\mathrm{loc}}(\mathbb R^2)).
\]
This strong convergence, together with the uniform $H^1$ bounds,
allows us to pass to the limit in the nonlinear terms in the
sense of distributions. Consequently, $(u,b)$ solves the original
MHD system with the initial data $(u_0,b_0)$. Moreover, since
\[
(u_N,b_N)|_{t=0}=(J_Nu_0,J_Nb_0)
\longrightarrow (u_0,b_0)
\quad\text{strongly in }H^1(\mathbb R^2),
\]
the initial condition is attained by the limit solution.
Furthermore, by weak lower semicontinuity, the limit satisfies
\[
(u,b)\in L^\infty(0,T_0;H^1(\mathbb R^2)),
\qquad
(\partial_xu,\partial_xb)
\in L^2(0,T_0;H^1(\mathbb R^2)).
\]

To prove the strong time continuity of the solution in
$H^1(\mathbb R^2)$, we define
\[
V=\big\{v\in H^1(\mathbb R^2):
\partial_xv\in H^1(\mathbb R^2)\big\},
\]
equipped with the norm
\[
\|v\|_V=\|v\|_{H^1}+\|\partial_xv\|_{H^1}.
\]
Then we have
\[
V\hookrightarrow H^1(\mathbb R^2)\hookrightarrow V'.
\]
The preceding estimates yield
\[
u,b\in L^2(0,T_0;V),
\qquad
\partial_tu,\partial_tb\in L^2(0,T_0;V').
\]
Therefore, the Lions--Magenes time continuity theorem (see \cite{Lionsm}) yields
\[
u,b\in C([0,T_0];H^1(\mathbb R^2)).
\]
This completes the proof of the asserted time continuity. The uniqueness of the local strong solution follows from the difference energy estimates established in the uniqueness argument below (see the proof of Theorem~\ref{Thm1}). Indeed, the same estimates apply on the local existence interval, since the regularity of the local strong solutions ensures the required integrability of the coefficients. Consequently, the local strong solution is unique.

Finally, regarding the continuation criterion, let $T^*$ be the maximal existence time of the strong
solution. Suppose that
\[
\int_0^{T^*}
\big(
\|u_1(t)\|_{L^\infty}^2
+\|b_1(t)\|_{L^\infty}^2
\big)\,dt<\infty.
\]
Repeating the argument used to derive \eqref{asqxgh56}, we have
\begin{align*}
&\frac{d}{dt}(\|u(t)\|_{H^1}^2+\|b(t)\|_{H^1}^2)+\|\partial_xu(t)\|_{H^1}^2
+\|\partial_xb(t)\|_{H^1}^2
\\&\leq C\big(
\|u_1(t)\|_{L^\infty}^2
+\|b_1(t)\|_{L^\infty}^2
\big)(\|u(t)\|_{H^1}^2+\|b(t)\|_{H^1}^2).
\end{align*}
By Gronwall's inequality, we obtain
\[
\sup_{0\leq t<T^*}(\|u(t)\|_{H^1}^2+\|b(t)\|_{H^1}^2)
+\int_0^{T^*}(\|\partial_xu(t)\|_{H^1}^2
+\|\partial_xb(t)\|_{H^1}^2)\,dt<\infty.
\]
Thus, the $H^1$ norm of the solution remains bounded up to
$T^*$. The local existence result can therefore be applied again
at a time sufficiently close to $T^*$, with an existence time
depending only on the uniform $H^1$ bound. This extends the
solution beyond $T^*$.
Therefore, we complete the proof of Lemma \ref{lem:local-existence}.
\end{proof}

In light of the local existence result and the continuation
criterion, it remains only to derive the
required a priori estimates.
Our approach is based on the Els\"asser formulation, which
allows us to exploit the interaction between the two
divergence-free vector fields. To this end, we introduce
\[
w^\pm\triangleq u\pm b,\qquad
w\triangleq(w^+,w^-),\qquad
w_1\triangleq(w_1^+,w_1^-),\qquad
w_2\triangleq(w_2^+,w_2^-).
\]
In these variables, system \eqref{MHD} becomes
\begin{equation}\label{eq:elsasser}
\partial_t w^\pm+w^\mp\cdot\nabla w^\pm+\nabla p
       =\partial_x^2w^\pm,
\end{equation}
\begin{equation}\label{asdfgw}
\nabla\cdot w^\pm=0.
\end{equation}
Moreover, taking the divergence of
\eqref{eq:elsasser} and using \eqref{asdfgw}, we obtain
\begin{align}\label{asdb1}
p=\sum_{i,j=1}^2R_iR_j(w_i^-w_j^+),
\qquad
R_j=\partial_j(-\Delta)^{-1/2},
\end{align}
\begin{equation}\label{sdfhnl}
\begin{aligned}
 -\Delta p&=\nabla\cdot
      \bigl(w_1^-\dx w^+ +w_1^+\dx w^-\bigr).
\end{aligned}
\end{equation}
The pressure therefore retains a useful anisotropic
structure, which can be exploited through suitable
estimates for double Riesz transforms.

To proceed, we denote
\[
 D\triangleq\norm{\dx w}_{L^{2}},\qquad Y\triangleq1+\norm w_{H^1}^2,\qquad Z\triangleq\norm{\dx\nabla w}_{L^{2}}^2 .
\]

The following proposition concerns the basic pressure estimates.
\begin{proposition}\label{prop:pressure}
For any $1<q\leq4$, it holds that
\begin{equation}\label{tylaq002}
\|p(t)\|_{L^q}
\leq C_q\|w(t)\|_{L^2}^{2/q}
D(t)^{2-2/q},
\end{equation}
and
\begin{equation}\label{tylaq003}
\int_0^T
\|p(t)\|_{L^q}^{q/(q-1)}\,\mathrm dt
\leq
C_q\|w(0)\|_{L^2}^{2q/(q-1)}.
\end{equation}
\end{proposition}

\begin{proof}
For simplicity, we write
\[
W=\|w\|_{L^{2}}.
\]
Recalling \eqref{asdb1}, we have
\begin{equation}\label{tsdgnm12}
p=R_1^2(w_1^-w_1^+)
+R_1R_2(w_1^-w_2^+) +R_2R_1(w_2^-w_1^+)
+R_2^2(w_2^-w_2^+).
\end{equation}
Since $\operatorname{div}w^\pm=0$, we have
\[
\partial_yw_2^\pm=-\partial_xw_1^\pm.
\]
Consequently, it holds
\[
\|\nabla w_2^\pm\|_{L^{2}}^2
=\|\partial_xw_2^\pm\|_{L^{2}}^2
+\|\partial_xw_1^\pm\|_{L^{2}}^2
\leq D^2,
\]
which yields
\begin{equation}\label{tylaq004}
\|\nabla w_2^\pm\|_{L^{2}}\leq D.
\end{equation}
Taking advantage of \eqref{sdhhyu001}, we have that, for $j=1,2$,
\begin{equation}\label{tylaq005}
\|R_1R_j(fg)\|_{L^{2}}
\leq C\|\Lambda_x^{1/2}(fg)\|_{L_y^1L_x^2}.
\end{equation}
By interpolation in the $x$ variable, one gets
\[
\|\Lambda_x^{1/2}(fg)(\cdot,y)\|_{L_x^2}
\leq
\|fg(\cdot,y)\|_{L_x^2}^{1/2}
\|\partial_x(fg)(\cdot,y)\|_{L_x^2}^{1/2}.
\]
Integrating with respect to $y$ and applying the
Cauchy--Schwarz inequality, we get
\begin{align}\label{tylaq006}
\|\Lambda_x^{1/2}(fg)\|_{L_y^1L_x^2}
 \leq
\|fg\|_{L_y^1L_x^2}^{1/2}
\|\partial_x(fg)\|_{L_y^1L_x^2}^{1/2}.
\end{align}
By the one-dimensional Gagliardo--Nirenberg inequality,
\[
\|h\|_{L_x^\infty}^2
\leq C\|h\|_{L_x^2}\|\partial_xh\|_{L_x^2},
\]
we have
\begin{align}\label{tylaq007}
\|fg\|_{L_y^1L_x^2}
&\leq
\int_{\mathbb R}
\|f(\cdot,y)\|_{L_x^\infty}
\|g(\cdot,y)\|_{L_x^2}\,\mathrm dy \nonumber\\
&\leq
C\int_{\mathbb R}
\|f(\cdot,y)\|_{L_x^2}^{1/2}
\|\partial_xf(\cdot,y)\|_{L_x^2}^{1/2}
\|g(\cdot,y)\|_{L_x^2}\,\mathrm dy \nonumber\\
&\leq
C\|f\|_{L^2}^{1/2}
\|\partial_xf\|_{L^2}^{1/2}
\|g\|_{L^2} \nonumber\\
&\leq
C(\|f\|_{L^2}+\|g\|_{L^2})^{3/2}
(\|\partial_xf\|_{L^2}
+\|\partial_xg\|_{L^2})^{1/2}.
\end{align}
Similarly, applying the same argument to
\[
\partial_x(fg)=(\partial_xf)g+f(\partial_xg),
\]
we obtain
\begin{align}\label{tylaq008}
\|\partial_x(fg)\|_{L_y^1L_x^2}
\leq C
(\|f\|_{L^2}+\|g\|_{L^2})^{1/2}
(\|\partial_xf\|_{L^2}
+\|\partial_xg\|_{L^2})^{3/2}.
\end{align}
Putting \eqref{tylaq007} and \eqref{tylaq008} into \eqref{tylaq006} gives
\begin{equation}\label{tylaq009}
\begin{aligned}
\|\Lambda_x^{1/2}(fg)\|_{L_y^1L_x^2}
\leq C&
(\|f\|_{L^2}+\|g\|_{L^2})
(\|\partial_xf\|_{L^2}
+\|\partial_xg\|_{L^2}).
\end{aligned}
\end{equation}
We point out that \eqref{tylaq009} can also be deduced via fractional Leibniz rule. Indeed, we have
\begin{align}
\|\Lambda_x^{1/2}(fg)(\cdot,y)\|_{L_x^2}
\leq&
C\|\Lambda_x^{1/2}f(\cdot,y)\|_{L_x^4}\|g(\cdot,y)\|_{L_x^4}
+C\|\Lambda_x^{1/2}g(\cdot,y)\|_{L_x^4}\|f(\cdot,y)\|_{L_x^4}\nonumber\\
\leq&
C\|f(\cdot,y)\|_{L_x^2}^{\frac{1}{4}}
\|\partial_xf(\cdot,y)\|_{L_x^2}^{\frac{3}{4}}
\|g(\cdot,y)\|_{L_x^2}^{\frac{3}{4}}\|\partial_xg(\cdot,y)\|_{L_x^2}^{\frac{1}{4}}
\nonumber\\&+C\|g(\cdot,y)\|_{L_x^2}^{\frac{1}{4}}
\|\partial_xg(\cdot,y)\|_{L_x^2}^{\frac{3}{4}}
\|f(\cdot,y)\|_{L_x^2}^{\frac{3}{4}}\|\partial_xf(\cdot,y)\|_{L_x^2}^{\frac{1}{4}},\nonumber
\end{align}
which implies
\begin{align}
\|\Lambda_x^{1/2}(fg)\|_{L_y^1L_x^2}
\leq&
C\|f(x,y)\|_{L_y^2L_x^2}^{\frac{1}{4}}
\|\partial_xf(x,y)\|_{L_y^2L_x^2}^{\frac{3}{4}}
\|g(x,y)\|_{L_y^2L_x^2}^{\frac{3}{4}}
\|\partial_xg(x,y)\|_{L_y^2L_x^2}^{\frac{1}{4}}
\nonumber\\&+C\|g(x,y)\|_{L_y^2L_x^2}^{\frac{1}{4}}
\|\partial_xg(x,y)\|_{L_y^2L_x^2}^{\frac{3}{4}}
\|f(x,y)\|_{L_y^2L_x^2}^{\frac{3}{4}}\|\partial_xf(x,y)
\|_{L_y^2L_x^2}^{\frac{1}{4}}\nonumber\\
\leq&
C(\|f\|_{L^{2}}+\|g\|_{L^{2}})
(\|\partial_xf\|_{L^{2}}+\|\partial_xg\|_{L^{2}}).\nonumber
\end{align}
Combining \eqref{tylaq005} and \eqref{tylaq009}, we obtain
\begin{equation}\label{tylaq010}
\begin{aligned}
\|R_1R_j(fg)\|_{L^{2}}
\leq C&
(\|f\|_{L^{2}}+\|g\|_{L^{2}})
(\|\partial_xf\|_{L^{2}}+\|\partial_xg\|_{L^{2}}),
\qquad j=1,2.
\end{aligned}
\end{equation}
Applying \eqref{tylaq010} to the first three terms of the
right-hand side of \eqref{tsdgnm12}, we find
\begin{equation}\label{tylaq012}
\begin{aligned}
 \|R_1^2(w_1^-w_1^+)\|_{L^{2}} +\|R_1R_2(w_1^-w_2^+)\|_{L^{2}}
+\|R_2R_1(w_2^-w_1^+)\|_{L^{2}}
\leq CWD.
\end{aligned}
\end{equation}
For the last term, in light of \eqref{tylaq004}, we have
\begin{align}\label{tylaq013}
\|R_2^2(w_2^-w_2^+)\|_{L^{2}}
&\leq
\|w_2^-w_2^+\|_{L^{2}}\nonumber
\\
&\leq C\|w_2^-\|_{L^{4}}\|w_2^+\|_{L^{4}}\nonumber\\
&\leq C
\|w_2^-\|_{L^{2}}^{1/2}\|\nabla w_2^-\|_{L^{2}}^{1/2}
\|w_2^+\|_{L^{2}}^{1/2}
\|\nabla w_2^+\|_{L^{2}}^{1/2}\nonumber\\
&\leq CWD.
\end{align}
Consequently, combining \eqref{tylaq012} and \eqref{tylaq013} implies
\begin{equation}\label{tylaq014}
\|p\|_{L^{2}}\leq CWD.
\end{equation}

We next show
\begin{equation}\label{tylaq015}
\|p\|_{L^{4}}\leq CW^{1/2}D^{3/2}.
\end{equation}
To show \eqref{tylaq015}, we first deduce from \eqref{usyy028} that for $j=1,2$
\[
\|R_1R_j(fg)\|_{L^{4}}
\leq C\|\partial_x(fg)\|_{L_y^1L_x^2},
\]
which along with \eqref{tylaq008} shows
\[
\|R_1R_j(fg)\|_{L^{4}}
\leq C
(\|f\|_{L^{2}}+\|g\|_{L^{2}})^{1/2}
(\|\partial_xf\|_{L^{2}}+\|\partial_xg\|_{L^{2}})^{3/2}.
\]
Summing over the first three terms of the
right-hand side of \eqref{tsdgnm12} yields
\[
\begin{aligned}
 \|R_1^2(w_1^-w_1^+)\|_{L^{4}} +\|R_1R_2(w_1^-w_2^+)\|_{L^{4}}
+\|R_2R_1(w_2^-w_1^+)\|_{L^{4}}
\leq CW^{1/2}D^{3/2}.
\end{aligned}
\]
For the remaining term, the $L^4$ boundedness of $R_2^2$
gives
\[
\begin{aligned}
\|R_2^2(w_2^-w_2^+)\|_{L^{4}}
&\leq C\|w_2^-\|_{L^{8}}\|w_2^+\|_{L^{8}}\\
&\leq C
\|w_2^-\|_{L^{2}}^{1/4}\|\nabla w_2^-\|_{L^{2}}^{3/4}\|w_2^+\|_{L^{2}}^{1/4}
\|\nabla w_2^+\|_{L^{2}}^{3/4}\\
&\leq CW^{1/2}D^{3/2}.
\end{aligned}
\]
We thus obtain \eqref{tylaq015}.

Since the double Riesz transforms are of weak type
$(1,1)$, one obtains
\[
\begin{aligned}
\|p\|_{L^{1,\infty}}
&\leq C\sum_{i,j=1}^{2}\|w_i^-w_j^+\|_{L^{1}}\\
&\leq C\|w^-\|_{L^{2}}\|w^+\|_{L^{2}}\\
&\leq CW^2.
\end{aligned}
\]
For $1<q\leq2$, Marcinkiewicz interpolation between
weak $L^1$ and strong $L^2$ gives
\[
\begin{aligned}
\|p\|_{L^{q}}
&\leq C_q
\|p\|_{L^{1,\infty}}^{2/q-1}
\|p\|_{L^{2}}^{2-2/q}\\
&\leq C_q
(W^2)^{2/q-1}(WD)^{2-2/q}\\
&=C_qW^{2/q}D^{2-2/q}.
\end{aligned}
\]
For $2\leq q\leq4$, interpolation between $L^2$
and $L^4$ yields
\[
\begin{aligned}
\|p\|_{L^{q}}
&\leq\|p\|_{L^{2}}^{4/q-1}\|p\|_{L^{4}}^{2-4/q}\\
&\leq C_q
(WD)^{4/q-1}
(W^{1/2}D^{3/2})^{2-4/q}\\
&=C_qW^{2/q}D^{2-2/q}.
\end{aligned}
\]
Consequently, we get \eqref{tylaq002}.
The basic energy inequality gives
\[
\sup_{0\leq t\leq T}\|w(t)\|_{L^2}^{2}
+\int_0^T D(t)^2\,\mathrm dt
\leq C\|w(0)\|_{L^2}^{2},
\]
which gives
\[
\begin{aligned}
\int_0^T\|p(t)\|_{L^q}^{q/(q-1)}\,\mathrm dt
&\leq
C_q\|w(0)\|_{L^2}^{2/(q-1)}
\int_0^T D(t)^2\,\mathrm dt\\
&\leq
C_q\|w(0)\|_{L^2}^{2q/(q-1)}.
\end{aligned}
\]
This is the desired estimate \eqref{tylaq003}.
We thus complete the proof of the proposition.
\end{proof}

We establish a uniform estimate for the horizontal components.
\begin{proposition}\label{prsvs1}
For any $q\in [2,\infty)$, it holds that
\begin{equation}\label{tylaq016}
 \sup_{0\leq t\leq T}\|w_1(t)\|_{L^q}
 \leq C_{q}.
\end{equation}
\end{proposition}

\begin{proof}
For the case $q=2$, \eqref{tylaq016} is a direct consequence of the energy estimate. Therefore, it suffices to consider the case $q\in (2,\infty)$.
Recalling \eqref{sdfhnl} and using the Calder\'on--Zygmund inequality, we arrive at
\[
\begin{aligned}
\|\nabla p\|_{L^{\frac{2q}{q+2}}}
&\leq
\left\|\nabla\Delta^{-1}\nabla\cdot
      \bigl(w_1^-\dx w^+ +w_1^+\dx w^-\bigr)\right\|_{L^{\frac{2q}{q+2}}}\\
&\leq C_q\left(
\|w_1^-\partial_xw^+\|_{L^{\frac{2q}{q+2}}}
+\|w_1^+\partial_xw^-\|_{L^{\frac{2q}{q+2}}}
\right)\\
&\leq C_q\left(
\|w_1^-\|_{L^q}\|\partial_xw^+\|_{L^2}
+\|w_1^+\|_{L^q}\|\partial_xw^-\|_{L^2}
\right)\\
&\leq C_q\|\partial_xw\|_{L^2}\|w_1\|_{L^q}\\
&=C_qD\|w_1\|_{L^q},
\end{aligned}
\]
On the other hand, the Hardy--Littlewood--Sobolev inequality yields
\[
\begin{aligned}
\|p\|_{L^q}&\leq
\|\Delta^{-1}\nabla\cdot
      \bigl(w_1^-\dx w^+ +w_1^+\dx w^-\bigr)\|_{L^{q}}\\
&\leq C_q\bigl\| w_1^-\dx w^+ +w_1^+\dx w^-\bigr\|_{L^{\frac{2q}{q+2}}}\\
&\leq C_q\|\partial_xw\|_{L^2}
\|w_1\|_{L^q}\\
&=C_qD\|w_1\|_{L^q}.
\end{aligned}
\]
We thus derive
\begin{equation}\label{tylaq017}
 \begin{aligned}
 \|\nabla p\|_{L^{2q/(q+2)}}
   \leq C_q D\|w_1\|_{L^q},\qquad
 \|p\|_{L^q}
   \leq C_q D\|w_1\|_{L^q}.
 \end{aligned}
\end{equation}
For either choice of sign, we denote
$f=w_1^\pm$. The first component of \eqref{eq:elsasser} is
\begin{align}\label{asbmkp11}
 \partial_t f+w^\mp\cdot\nabla f+\partial_xp
 =\partial_x^2f.
\end{align}
Multiplying \eqref{asbmkp11} by $|f|^{q-2}f$, integrating with respect to the spatial variables and using \eqref{asdfgw}, we obtain
\begin{equation}\label{tylaq018}
 \frac1q\frac{\dd}{\dd t}\|f(t)\|_{L^q}^q
 + (q-1)\int_{\mathbb R^2}|f|^{q-2}|\partial_xf|^2\,\mathrm dx\,\mathrm dy
 = (q-1)\int_{\mathbb R^2}p|f|^{q-2}\partial_xf\,\mathrm dx\,\mathrm dy.
\end{equation}
It follows from H\"older's inequality that
\begin{align}\label{tylaq019}
 (q-1)\left|\int_{\mathbb R^2}p|f|^{q-2}\partial_xf\,\mathrm dx\,\mathrm dy\right|
 &\leq(q-1) \|p\|_{L^q}
       \bigl\||f|^{q/2-1}\bigr\|_{L^{2q/(q-2)}}
       \bigl\||f|^{q/2-1}\partial_xf\bigr\|_{L^2}\nonumber\\
 &=(q-1)\|p\|_{L^q}\|f\|_{L^q}^{q/2-1}
       \bigl\||f|^{q/2-1}\partial_xf\bigr\|_{L^2}\nonumber\\
 & \leq \frac{q-1}2
       \bigl\||f|^{q/2-1}\partial_xf\bigr\|_{L^2}^2
       +C_{q}\|p\|_{L^q}^2\|f\|_{L^q}^{q-2}.
\end{align}
Combining \eqref{tylaq018} and
\eqref{tylaq019}, and then using
\eqref{tylaq017}, we derive
\begin{equation}\label{tylaq020}
 \begin{aligned}
 \frac1q\frac{\dd}{\dd t}\|w_1^\pm(t)\|_{L^q}^q
  +\frac{q-1}2
   \bigl\||w_1^\pm|^{q/2-1}\partial_xw_1^\pm\bigr\|_{L^2}^2 \leq C_{q}D^2\|w_1\|_{L^q}^2
                    \|w_1^\pm\|_{L^q}^{q-2}.
 \end{aligned}
\end{equation}
Recall that $w_1=(w_1^+,w_1^-)$ and
\[
 \|w_1\|_{L^q}^2
 =\|w_1^+\|_{L^q}^2+\|w_1^-\|_{L^q}^2.
\]
Summing \eqref{tylaq020} over the two signs, we find
\begin{equation*}
 \frac{\dd}{\dd t}\|w_1(t)\|_{L^q}^q
 \leq C_{q}D^2\|w_1\|_{L^q}^q.
\end{equation*}
Gronwall's inequality yields
\begin{equation*}
 \sup_{0\leq t\leq T}\|w_1(t)\|_{L^q}
 \leq C_{q}.
\end{equation*}
This ends the proof of the proposition.
\end{proof}

We now establish a uniform estimate for the vertical components.
\begin{proposition}\label{prsvs2}
For any $m\in [2,10)$, it holds that
\begin{equation}\label{ads573}
\sup_{0\leq t\leq T}\|w_2(t)\|_{L^{m}}
\leq C_{m}.
\end{equation}
\end{proposition}

\begin{proof}
For simplicity, we denote
\[
v=w_2^\pm,\qquad f=w_1^\pm,\qquad
g=|v|^{m/2}.
\]
The second component of \eqref{eq:elsasser} satisfies
\[
\partial_tv+w^\mp\cdot\nabla v+\partial_yp
=\partial_x^2v.
\]
Multiplying this equation by $|v|^{m-2}v$, integrating over the spatial domain and using \eqref{asdfgw}, we have
\[
\frac1m\frac{d}{dt}\|v(t)\|_{L^{m}}^m
+(m-1)\int_{\mathbb R^2}
|v|^{m-2}|\partial_xv|^2\,dx\,dy
=
-\int_{\mathbb R^2}
\partial_yp\,|v|^{m-2}v\,dx\,dy.
\]
Integrating the pressure term by parts first in $y$ and then
in $x$, we find
\begin{align*}
-\int_{\mathbb R^2}\partial_yp\,|v|^{m-2}v\,dx\,dy
&=(m-1)\int_{\mathbb R^2}
p|v|^{m-2}\partial_yv\,dx\,dy\\
&=-(m-1)\int_{\mathbb R^2}
p|v|^{m-2}\partial_xf\,dx\,dy\\
&=(m-1)\int_{\mathbb R^2}
p_xf|v|^{m-2}\,dx\,dy\\
&\quad +(m-1)\int_{\mathbb R^2}
pf\,\partial_x(|v|^{m-2})\,dx\,dy.
\end{align*}
Notice that
\[
\|\partial_xg\|_{L^{2}}^2
=\frac{m^2}{4}\int_{\mathbb R^2}
|v|^{m-2}|\partial_xv|^2\,dx\,dy,
\]
we arrive at
\begin{align}\label{tylaq02we4}
\frac1m\frac{d}{dt}\|v(t)\|_{L^{m}}^m
+\frac{4(m-1)}{m^2}\|\partial_xg\|_{L^{2}}^2
={}&(m-1)\int_{\mathbb R^2}p_xf|v|^{m-2}\,dx\,dy\nonumber\\
&+(m-1)\int_{\mathbb R^2}
pf\,\partial_x(|v|^{m-2})\,dx\,dy.
\end{align}
To deal with the terms on the right-hand side of \eqref{tylaq02we4},
we recall the two-dimensional anisotropic Sobolev inequality due to Troisi \cite{TroisiIN}: if
$1<p_1,p_2<\infty$ and
\[
\frac1{p_1}+\frac1{p_2}>1,
\qquad
\frac1s=\frac12\left(
\frac1{p_1}+\frac1{p_2}-1
\right),
\]
then the following inequality holds
\begin{equation}\label{tylaq02wdh89}
\|h\|_{L^s(\mathbb R^2)}^2
\leq C_{p_1,p_2}
\|\partial_xh\|_{L^{p_1}(\mathbb R^2)}
\|\partial_yh\|_{L^{p_2}(\mathbb R^2)}.
\end{equation}
Applying \eqref{tylaq02wdh89} with
\[
s=\frac{4m}{m-2},\qquad p_1=2,\qquad p_2=\frac{m}{m-1},
\]
we have
\begin{equation}\label{dfnmi897}
\|g\|_{L^{s}}^2
\leq C_m\|\partial_xg\|_{L^{2}}
\|\partial_yg\|_{L^{m/(m-1)}}.
\end{equation}
Since $g=|v|^{m/2}$, the chain rule gives
\[
\partial_yg
=\frac m2|v|^{m/2-1}
\operatorname{sgn}(v)\partial_yv
=-\frac m2|v|^{m/2-1}
\operatorname{sgn}(v)\partial_xf.
\]
By H\"older's inequality, we obtain
\begin{align*}
\|\partial_yg\|_{L^{m/(m-1)}}
&\leq C_m
\big\||v|^{m/2-1}\big\|_{L^{2m/(m-2)}}
\|\partial_xf\|_{L^{2}}\\
&=C_m\|v\|_{L^{m}}^{m/2-1}\|\partial_xf\|_{L^{2}}\\
&\leq C_mD\|v\|_{L^{m}}^{m/2-1}.
\end{align*}
Inserting this estimate into
\eqref{dfnmi897}, we get
\begin{equation}\label{tylaq02we4-g-bound}
\|g\|_{L^{s}}^2
\leq C_mD\|\partial_xg\|_{L^{2}}
\|v\|_{L^{m}}^{m/2-1}.
\end{equation}

\smallskip
\noindent
\emph{Estimate of the first pressure term of \eqref{tylaq02we4}.}
We set
\[
P=\frac{8m}{10-m},
\qquad
q=\frac{4m}{3m-10}.
\]
Since $4\leq m<10$, both exponents are finite and greater
than $2$. A direct calculation gives
\begin{equation*}
\frac{1}{2P/(P+2)}+\frac1P+\frac1q=1.
\end{equation*}
We deduce from \eqref{tylaq02we4-g-bound} that
\begin{align}\label{tylaq02we4-interp}
\big\||v|^{m-2}\big\|_{L^{q}}
&\leq
\|g\|_{L^{2}}^{(m-4)/m}\|g\|_{L^{s}}\nonumber\\
&\leq
C_m\|v\|_{L^{m}}^{(m-4)/2}
D^{1/2}\|\partial_xg\|_{L^{2}}^{1/2}
\|v\|_{L^{m}}^{m/4-1/2}\nonumber\\
&=
C_mD^{1/2}\|\partial_xg\|_{L^{2}}^{1/2}
\|v\|_{L^{m}}^{(3m-10)/4}.
\end{align}
Using
\eqref{tylaq017} and
\eqref{tylaq02we4-interp}, we obtain
\begin{align*}
\left|\int_{\mathbb R^2}p_xf|v|^{m-2}\,dx\,dy\right|
&\leq
\|p_x\|_{L^{2P/(P+2)}}
\|f\|_{L^{P}}
\big\||v|^{m-2}\big\|_{L^{q}}\\
&\leq
C_mD\|w_1\|_{L^{P}}
D^{1/2}\|\partial_xg\|_{L^{2}}^{1/2}
\|v\|_{L^{m}}^{(3m-10)/4}\\
&\leq
C_mD^{3/2}\|\partial_xg\|_{L^{2}}^{1/2}
\|v\|_{L^{m}}^{(3m-10)/4}
\\
&\leq
\varepsilon\|\partial_xg\|_{L^{2}}^2
+C_{m,\varepsilon}D^2
\|v\|_{L^{m}}^{(3m-10)/3}\\
&\leq
\varepsilon\|\partial_xg\|_{L^{2}}^2
+C_{m,\varepsilon}D^2
(1+\|v\|_{L^{m}}^{m}).
\end{align*}
Here and in what follows, we use \eqref{tylaq016} at the
fixed exponents $P$ and $m$. Hence, one has
\begin{equation}\label{tylaq02we4-first-pressure}
\left|\int_{\mathbb R^2}p_xf|v|^{m-2}\,dx\,dy\right|
\leq
\varepsilon\|\partial_xg\|_{L^{2}}^2
+C_{m,\varepsilon}D^2
(1+\|v\|_{L^{m}}^{m}).
\end{equation}

\smallskip
\noindent
\emph{Estimate of the second pressure term of \eqref{tylaq02we4}.}
For $m\geq4$, the chain rule gives
\[
\partial_x(|v|^{m-2})
=(m-2)|v|^{m-3}
\operatorname{sgn}(v)\partial_xv.
\]
On the other hand,
\[
\partial_xg
=\frac m2|v|^{m/2-1}
\operatorname{sgn}(v)\partial_xv.
\]
Consequently, we get
\[
\partial_x(|v|^{m-2})
=\frac{2(m-2)}m
|v|^{m/2-2}\partial_xg.
\]
It follows that, for $m>4$
\begin{align}\label{tsdthk245}
\|\partial_x(|v|^{m-2})\|_{L^{m/(m-2)}}
&\leq
C_m\big\||v|^{m/2-2}\big\|_{L^{2m/(m-4)}}
\|\partial_xg\|_{L^{2}}
\nonumber\\
&\leq
C_m\|v\|_{L^{m}}^{(m-4)/2}
\|\partial_xg\|_{L^{2}}.
\end{align}
For $m=4$, the same estimate follows directly
from $\partial_x(|v|^2)=2v\partial_xv$ and
$\partial_xg=2|v|\operatorname{sgn}(v)\partial_xv$;
in this case the factor $\|v\|_{L^{m}}^{(m-4)/2}$ is interpreted
as $1$.
By H\"older's inequality, together with
\eqref{tylaq017} and \eqref{tsdthk245}, we obtain
\begin{align}\label{tylaq02we4-second-pressure}
\left|\int_{\mathbb R^2}
pf\,\partial_x(|v|^{m-2})\,dx\,dy\right|
&\leq
\|p\|_{L^{m}}\|f\|_{L^{m}}
\|\partial_x(|v|^{m-2})\|_{L^{m/(m-2)}}\nonumber\\
&\leq
C_mD\|w_1\|_{L^{m}}\|f\|_{L^{m}}
\|\partial_xg\|_{L^{2}}\|v\|_{L^{m}}^{(m-4)/2}\nonumber\\
&\leq
C_mD\|\partial_xg\|_{L^{2}}
\|v\|_{L^{m}}^{(m-4)/2}\nonumber\\
&
\leq
\varepsilon\|\partial_xg\|_{L^{2}}^2
+C_{m,\varepsilon}D^2\|v\|_{L^{m}}^{m-4}\nonumber\\
&\leq
\varepsilon\|\partial_xg\|_{L^{2}}^2
+C_{m,\varepsilon}D^2
(1+\|v\|_{L^{m}}^{m}).
\end{align}
Substituting
\eqref{tylaq02we4-first-pressure} and
\eqref{tylaq02we4-second-pressure} into
\eqref{tylaq02we4}, choosing $\varepsilon$ sufficiently small, we conclude
\begin{equation}\label{tylaq02we4-m-energy}
\frac{d}{dt}\|v(t)\|_{L^{m}}^m
+c_{m}\|\partial_xg\|_{L^{2}}^2
\leq
C_{m}D^2(1+\|v\|_{L^{m}}^m).
\end{equation}
Gronwall's inequality applied to
\eqref{tylaq02we4-m-energy} gives
\[
\sup_{0\leq t\leq T}\|w_2^\pm(t)\|_{L^{m}}^m
\leq
C,
\qquad 4\leq m<10.
\]
For $2\leq m<4$, the same conclusion follows by
interpolation between the $L^2$ energy bound and the
estimate at $m=4$. We thus have
\begin{equation*}
\sup_{0\leq t\leq T}\|w_2(t)\|_{L^{m}}
\leq C,
\qquad 2\leq m<10.
\end{equation*}
We therefore complete the proof of the proposition.
\end{proof}

We now establish a uniform estimate for the pressure.
\begin{proposition}\label{prsvs3}
For any $q\in (1,5)$ and $s\in [0,1)$, it holds that
\begin{align}\label{eq:asd2}
\|p(t)\|_{L^{q}}
\leq C_q,
\end{align}
\begin{equation}\label{eq:asdl}
\int_0^T\|p(t)\|_{H^s}^2\,dt
\leq C_s,
\end{equation}
where the constant \(C_s\) may depend on \(s\), and
no uniformity as \(s\to1^-\) is asserted.
\end{proposition}

\begin{proof}
Combining \eqref{tylaq016} and
\eqref{ads573}, we obtain for any
$q\in (1,5)$,
\begin{align}\label{knp972}
\|p(t)\|_{L^{q}}
 \leq
C_q\|w^-(t)\|_{L^{2q}}\|w^+(t)\|_{L^{2q}}
 \leq C_q,
\end{align}
which is \eqref{eq:asd2}.

Denoting $\Lambda^s\triangleq(-\Delta)^{s/2}$, we derive from \eqref{sdfhnl} that
\[
\Lambda^sp
=
\Lambda^{s-2}\nabla\cdot
\left(w_1^-\partial_xw^+
+w_1^+\partial_xw^-\right).
\]
The Hardy--Littlewood--Sobolev inequality gives
\[
\|\Lambda^sp\|_{L^{2}}
\leq
C_s
\|w_1^-\partial_xw^+
+w_1^+\partial_xw^-\|_{L^{2/(2-s)}}
\leq
C_s\|w_1\|_{L^{2/(1-s)}}
\|\partial_xw\|_{L^{2}}
 \leq C_sD.
 \]
We therefore obtain for $s\in (0,1)$
\begin{equation}\label{eq:p-s}
\|\Lambda^sp(t)\|_{L^{2}}\leq C_sD(t).
\end{equation}
Moreover, it follows from \eqref{tylaq003} that
\[
\int_0^T\|p(t)\|_{L^{2}}^2\,dt\leq C.
\]
Combining this estimate with \eqref{eq:p-s} and the basic energy inequality,
we conclude that
\begin{equation}
\int_0^T\|p(t)\|_{H^s}^2\,dt
\leq C_s,
\qquad 0\leq s<1,\nonumber
\end{equation}
which is \eqref{eq:asdl}.
This completes the proof.
\end{proof}

The following proposition establishes a logarithmic moment estimate for the horizontal components, which plays a crucial role in closing the global $H^1$ estimate.
\begin{proposition}\label{prsvs4}
For $r\geq8$, the following inequality holds
\begin{equation}\label{eaxnm998}
\partial_tM(r,t)
\leq
CrD(t)^2M(\log r,t),
\end{equation}
where $M(r,t)$ is defined by
\[
M(r,t)
\triangleq
\sum_\pm
\max\left\{1,\|w_1^\pm(t)\|_{L^{2r}}^2\right\}.
\]
\end{proposition}

\begin{proof}
For simplicity, we still denote $f=w_1^\pm$. During the proof, we decompose the pressure into low and high frequencies.
To this end, let $\chi\in C_c^\infty(\mathbb R^2)$ satisfy
\[
\chi(\xi,\zeta)=1
\quad\text{if }|(\xi,\zeta)|\leq1,
\qquad
\chi(\xi,\zeta)=0
\quad\text{if }|(\xi,\zeta)|\geq2.
\]
We set
\[
N=r^6,
\qquad
\widehat{p_L}(\xi,\zeta)
=
\chi\left(\frac{(\xi,\zeta)}{N}\right)
\widehat p(\xi,\zeta),
\qquad
p_H=p-p_L.
\]
Consequently, we have
\[
p=p_L+p_H.
\]
Testing \eqref{asbmkp11} with
$|f|^{2r-2}f$, we obtain
\begin{align}\label{qwse4231}
\frac1{2r}\frac{\mathrm d}{\mathrm dt}
\|f(t)\|_{L^{2r}}^{2r}
+ (2r-1)\||f|^{r-1}\partial_xf\|_{L^{2}}^{2}
&=
(2r-1)
\int_{\mathbb R^2}
p|f|^{2r-2}\partial_xf\,\mathrm dx\,\mathrm dy\nonumber\\
&=
(2r-1)
\underbrace{\int_{\mathbb R^2}
p_L|f|^{2r-2}\partial_xf\,\mathrm dx\,\mathrm dy}_{I_{L}}\nonumber\\&\quad+(2r-1)\underbrace{
\int_{\mathbb R^2}
p_H|f|^{2r-2}\partial_xf\,\mathrm dx\,\mathrm dy}_{I_{H}}.
\end{align}

We first deal with $I_{L}$. Thanks to the Bernstein inequality, one has
\[
\|\nabla p_L\|_{L^{2}}
\leq
CN^{1/\log r}
\|\nabla p\|_{L^{2\log r/(1+\log r)}}.
\]
Applying \eqref{tylaq017}, we get
\[
\|\nabla p\|_{L^{2\log r/(1+\log r)}}
\leq
CD\|w_1\|_{L^{2\log r}}.
\]
Moreover,
\[
N^{1/\log r}
=(r^6)^{1/\log r}=e^6.
\]
Therefore, we have
\begin{equation}\label{sdvb963}
\|\nabla p_L\|_{L^{2}}
\leq CDM(\log r,t)^{1/2}.
\end{equation}
We emphasize that the constant in the Calder\'on--Zygmund estimate is uniform, since the corresponding Lebesgue exponent remains in a compact subinterval of \((1,\infty)\). Actually, we have
\[
\frac{2\log r}{1+\log r}
\in\left[\frac43,2\right],
\qquad r\geq8.
\]

We next establish a trace estimate for $p_L$. For each
fixed $\xi$, the Cauchy--Schwarz inequality in $\zeta$
gives
\begin{align*}
|\xi|
\left(\int_{\mathbb R}
|\widehat{p_L}(\xi,\zeta)|\,d\zeta\right)^2
 \leq
|\xi|
\left(\int_{\mathbb R}
\frac{d\zeta}{\xi^2+\zeta^2}\right)
\left(\int_{\mathbb R}
(\xi^2+\zeta^2)
|\widehat{p_L}(\xi,\zeta)|^2\,d\zeta\right).
\end{align*}
Since
\[
\int_{\mathbb R}
\frac{d\zeta}{\xi^2+\zeta^2}
=\frac{\pi}{|\xi|},
\]
we obtain
\[
|\xi|
\left(\int_{\mathbb R}
|\widehat{p_L}(\xi,\zeta)|\,d\zeta\right)^2
\leq
\pi\int_{\mathbb R}
(\xi^2+\zeta^2)|\widehat{p_L}(\xi,\zeta)|^2\,d\zeta.
\]
Using the inverse Fourier transform in the vertical variable and
Plancherel's theorem in the horizontal variable, we deduce
\begin{equation}\label{eq:trace}
\sup_{y\in\mathbb R}
\|\Lambda_x^{1/2}p_L(\cdot,y)\|_{L_x^2}
\leq C\|\nabla p_L\|_{L^{2}}.
\end{equation}
To proceed, we define
\[
A_f(y)
=
\||f|^{r-1}\partial_xf(\cdot,y)\|_{L_x^2},
\qquad
G_f(y)
=
\||f|^{r-1}(\cdot,y)\|_{L_x^2}.
\]
We also denote
\[
A_f=\|A_f(\cdot)\|_{L_y^2},
\qquad
G_f=\|G_f(\cdot)\|_{L_y^2}.
\]
This implies
\[
A_f=\||f|^{r-1}\partial_xf\|_{L^{2}},
\qquad
G_f=\||f|^{r-1}\|_{L^{2}}.
\]
For each fixed $y$, the one-dimensional fundamental theorem
of calculus gives
\[
\|f(\cdot,y)\|_{L_x^\infty}^{2r-1}
\leq
(2r-1)\int_{\mathbb R}
|f|^{2r-2}|\partial_xf|\,dx.
\]
It follows from the Cauchy--Schwarz inequality that
\begin{equation}\label{zhjkds13}
\|f(\cdot,y)\|_{L_x^\infty}^{2r-1}
\leq
(2r-1)G_f(y)A_f(y).
\end{equation}
Thanks to the one-dimensional interpolation inequality, we get
\[
\|\Lambda_x^{1/2}H\|_{L_x^{2}}^2
\leq
\|H\|_{L_x^{2}}\|\partial_xH\|_{L_x^{2}},
\]
which guarantees
\[
\|\Lambda_x^{1/2}(|f|^{2r-2}f)\|_{L_x^{2}}^2
\leq
\||f|^{2r-2}f\|_{L_x^{2}}
\|\partial_x(|f|^{2r-2}f)\|_{L_x^{2}}.
\]
Keeping in mind the identity
\[
\partial_x(|f|^{2r-2}f)
=(2r-1)|f|^{2r-2}\partial_xf,
\]
we have
\[
\|\partial_x(|f|^{2r-2}f)\|_{L_x^{2}}
\leq
(2r-1)\|f\|_{L_x^{\infty}}^{r-1}A_f(y).
\]
Furthermore, it yields
\[
\||f|^{2r-2}f\|_{L_x^{2}}
\leq
\|f\|_{L_x^{\infty}}^{r}\||f|^{r-1}\|_{L_x^{2}}
\leq
\|f\|_{L_x^{\infty}}^rG_f(y).
\]
Combining these estimates with \eqref{zhjkds13},
we obtain
\begin{align*}
\|\Lambda_x^{1/2}(|f|^{2r-2}f)\|_{L_x^{2}}^2
\leq
C(2r-1)^2
G_f(y)^2A_f(y)^2,
\end{align*}
equivalently
\[
\|\Lambda_x^{1/2}(|f|^{2r-2}f)(\cdot,y)\|_{L_x^{2}}
\leq
C(2r-1)G_f(y)A_f(y).
\]
Integrating in $y$ and using Cauchy--Schwarz gives
\begin{equation}\label{eq:power-half-integral}
\int_{\mathbb R}
\|\Lambda_x^{1/2}(|f|^{2r-2}f)(\cdot,y)\|_{L_x^{2}}\,dy
\leq C(2r-1)A_fG_f.
\end{equation}
By means of the identity
\[
|f|^{2r-2}\partial_xf
=\frac1{2r-1}
\partial_x(|f|^{2r-2}f),
\]
we have
\[I_L=
\frac1{2r-1}\int_{\mathbb R^2}
p_L\partial_x(|f|^{2r-2}f)\,\mathrm dx\,\mathrm dy
\]
Splitting the horizontal derivative into two half
derivatives in the Fourier pairing and making use of \eqref{eq:trace} as well as \eqref{eq:power-half-integral}, we conclude
\begin{align*}
|I_L|&\leq
\frac{C}{2r-1}
\int_{\mathbb R}\|\Lambda_x^{1/2}p_L(\cdot,y)\|_{L_x^{2}}
\|\Lambda_x^{1/2}(|f|^{2r-2}f)(\cdot,y)\|_{L_x^{2}}\,dy\\
&\leq
\frac{C}{2r-1}\sup_y\|\Lambda_x^{1/2}p_L(\cdot,y)\|_{L_x^{2}}
\int_{\mathbb R}
\|\Lambda_x^{1/2}(|f|^{2r-2}f)(\cdot,y)\|_{L_x^{2}}\,dy\\
&\leq
C\|\nabla p_L\|_{L^{2}} A_fG_f.
\end{align*}
Using \eqref{sdvb963} and Young's inequality, we
conclude that
\begin{equation}\label{fryt268}
|I_L|
\leq
\frac 14A_f^2
+CD^2M(\log r,t)G_f^2.
\end{equation}

Now we move to deal with $I_{H}$. To this end, we recall the following mixed-norm interpolation inequalities
\begin{equation}\label{dbnvh897}
\begin{aligned}
\|h\|_{L_x^{7/3}L_y^\infty}
&\leq
C\|h\|_{L^{3}}^{3/7}
\|\Lambda_y^{3/4}h\|_{L^{2}}^{4/7},\\
\|g\|_{L_x^{14}L_y^2}
&\leq
C\|g\|_{L^{2}}^{4/7}\|\partial_xg\|_{L^{2}}^{3/7}.
\end{aligned}
\end{equation}
The above inequalities follow from the
one-dimensional interpolation inequalities. Indeed, we have
\begin{equation*}
\begin{aligned}
\|h(x,\cdot)\|_{L_y^\infty}
&\leq
C\|h(x,\cdot)\|_{L_y^{3}}^{3/7}
\|\Lambda_y^{3/4}h(x,\cdot)\|_{L_y^{2}}^{4/7},\\
\|g(\cdot,y)\|_{L_x^{14}}
&\leq
C\|g(\cdot,y)\|_{L_x^{2}}^{4/7}\|\partial_xg(\cdot,y)\|_{L_x^{2}}^{3/7}.
\end{aligned}
\end{equation*}
We thus obtain
\begin{equation*}
\begin{aligned}
\|h(x,y)\|_{L_x^{7/3}L_y^\infty}
&\leq
C\|h(x,y)\|_{L_x^{3}L_y^{3}}^{3/7}
\|\Lambda_y^{3/4}h(x,y)\|_{L_x^{2}L_y^{2}}^{4/7},\\
\|g\|_{L_x^{14}L_y^2}\leq\|g(x,y)\|_{L_y^2L_x^{14}}
&\leq
C\|g(x,y)\|_{L_y^2L_x^{2}}^{4/7}\|\partial_xg(x,y)\|_{L_y^2L_x^{2}}^{3/7},
\end{aligned}
\end{equation*}
where in the last line we have used Minkowski's inequality. Consequently, we get the desired inequalities stated in \eqref{dbnvh897}.
We apply \eqref{dbnvh897} to $h=p_H$ and
$g=|f|^{r-1}$. Since the high-frequency cutoff is supported
away from the origin, the frequency localization gives
\[
\|\Lambda_y^{3/4}p_H\|_{L^{2}}
\leq
CN^{-1/8}\|\Lambda^{7/8}p\|_{L^{2}}.
\]
By \eqref{eq:p-s} at $s=7/8$, we derive
\[
\|\Lambda^{7/8}p\|_{L^{2}}\leq CD.
\]

Since \(\chi\in C_c^\infty(\mathbb R^2)\), its inverse Fourier transform \(K=\mathcal F^{-1}\chi\) belongs to the Schwartz class. By the definition of \(p_L\), we have
\[
p_L=K_N*p,
\qquad
K_N(x,y)=N^2K(Nx,Ny).
\]
In particular, one has
\[
\|K_N\|_{L^1(\mathbb R^2)}
=\|K\|_{L^1(\mathbb R^2)},
\]
which is independent of \(N\). Consequently, it follows from Young's convolution inequality that
\[
\begin{aligned}
\|p_L\|_{L^3}
 \leq \|K_N\|_{L^1}\|p\|_{L^3} \leq C\|p\|_{L^3}.
\end{aligned}
\]
Recalling \eqref{knp972} with \(q=3\), we obtain
\[
\|p_H\|_{L^3}
\leq \|p\|_{L^3}+\|p_L\|_{L^3}
\leq C\|p\|_{L^3}
\leq C,
\]
where the constant is independent of \(N\).
It thus follows from the first inequality in \eqref{dbnvh897}
that
\begin{equation}\label{eq:pH-mixed}
\|p_H\|_{L_x^{7/3}L_y^\infty}
\leq
CN^{-1/14}D^{4/7}.
\end{equation}

For $g=|f|^{r-1}$, it follows from the second inequality in \eqref{dbnvh897} that
\[
\|g\|_{L_x^{14}L_y^2}
\leq
CG_f^{4/7}\|\partial_xg\|_{L^{2}}^{3/7}.
\]
Moreover,
\[
\partial_xg
=(r-1)|f|^{r-2}\operatorname{sgn}(f)\partial_xf.
\]
Writing
\[
|f|^{r-2}|\partial_xf|
=
\bigl(|f|^{r-1}|\partial_xf|\bigr)^{(r-2)/(r-1)}
|\partial_xf|^{1/(r-1)},
\]
and applying H\"older's inequality, we obtain
\begin{equation}\label{dfvbr542}
\|\partial_xg\|_{L^{2}}
\leq
(r-1)D^{1/(r-1)}
A_f^{(r-2)/(r-1)}.
\end{equation}
Using \eqref{eq:pH-mixed}, H\"older's inequality ensures
\begin{align*}
|I_H|
&\leq
\|p_H\|_{L_x^{7/3}L_y^\infty}
\||f|^{r-1}\|_{L_x^{14}L_y^2}
\||f|^{r-1}\partial_xf\|_{L_x^{2}L_y^2}\\
&\leq
CN^{-1/14}D^{4/7}
G_f^{4/7}
\|\partial_xg\|_{L^{2}}^{3/7}A_f,
\end{align*}
which together with \eqref{dfvbr542} yields
\begin{align*}
|I_H|
&\leq
C(r-1)^{3/7}N^{-1/14}
A_f^{1+3(r-2)/(7(r-1))}
D^{4/7+3/(7(r-1))}
G_f^{4/7}.
\end{align*}
For simplicity, we denote
\[
\sigma\triangleq\frac47+\frac{3}{7(r-1)}.
\]
Hence, one gets
\begin{equation}\label{dfvcx4678}
|I_H|
\leq
C(r-1)^{3/7}N^{-1/14}
A_f^{2-\sigma}D^\sigma G_f^{4/7}.
\end{equation}
Keeping in mind $N=r^6$, we conclude
\[
(r-1)^{3/7}N^{-1/14}
\leq Cr^{3/7}r^{-3/7}\leq C.
\]
Furthermore, for $r\geq8$,
\[
\frac47\leq\sigma<1,
\qquad
\frac{8}{7\sigma}\leq2.
\]
Applying Young's inequality to
\eqref{dfvcx4678}, we obtain
\begin{align}\label{hplrsv784}
|I_H|&\leq C A_f^{2-\sigma}D^\sigma G_f^{4/7}\nonumber\\&
\leq
\frac{1}{4} A_f^2
+C D^2G_f^{8/(7\sigma)}\nonumber\\&\leq
\frac{1}{4} A_f^2
+C D^2(1+G_f^2).
\end{align}
Inserting \eqref{fryt268}
and \eqref{hplrsv784} into \eqref{qwse4231}, we obtain
\[
\begin{aligned}
\frac1{2r}\frac{\mathrm d}{\mathrm dt}
\|f(t)\|_{L^{2r}}^{2r}
+\frac{2r-1}{2}A_f^2
\leq
CrD(t)^2
\bigl(1+M(\log r,t)G_f^2\bigr).
\end{aligned}
\]
In particular,
\begin{equation}\label{slkqxk989}
\frac{\mathrm d}{\mathrm dt}
\|f(t)\|_{L^{2r}}^{2r}
\leq
Cr^2D(t)^2
\bigl(1+M(\log r,t)G_f^2\bigr).
\end{equation}
We now divide by the appropriate power of
$\|f\|_{L^{2r}}$.
On the set where $\|f\|_{L^{2r}}>1$, we get
\[
\begin{aligned}
G_f^2
 =\int_{\mathbb R^2}|f|^{2r-2}\,\mathrm dx\,\mathrm dy \leq \|f\|_{L^{2r-2}}^{2r-2}\leq
\|f\|_{L^2}^{2/(r-1)}
\|f\|_{L^{2r}}^{(2r^2-4r)/(r-1)}.
\end{aligned}
\]
Consequently, the basic energy estimate yields
\[
\frac{G_f^2}{\|f\|_{L^{2r}}^{2r-2}}
\leq
\left(
\frac{\|f\|_{L^2}}{\|f\|_{L^{2r}}}
\right)^{2/(r-1)}\leq C.
\]
Using \eqref{slkqxk989} and noticing $M(\log r,t)\geq1$, we therefore obtain
\[
\begin{aligned}
\frac{\mathrm d}{\mathrm dt}
\|f\|_{L^{2r}}^2
 =
\frac1r
\|f\|_{L^{2r}}^{2-2r}
\frac{\mathrm d}{\mathrm dt}
\|f\|_{L^{2r}}^{2r} \leq
CrD(t)^2M(\log r,t).
\end{aligned}
\]
The same estimate holds for the truncated quantity
$\max\{1,\|f\|_{L^{2r}}^2\}$. Summing over both signs, we conclude that
\begin{equation*}
\partial_tM(r,t)
\leq
CrD(t)^2M(\log r,t),
\qquad r\geq8.
\end{equation*}
This completes the proof of the proposition.
\end{proof}

With the above propositions in hand, we are able to prove Theorem \ref{Thm1}.

\begin{proof}[The proof of Theorem \ref{Thm1}]
To begin with, we define the auxiliary function
\[
\Phi(r)=
\begin{cases}
1,
&2\leq r\leq\log8,\\[1mm]
1+\displaystyle\frac{7(r-\log8)}{8-\log8},
&\log8<r\leq8,\\[3mm]
r\Phi(\log r),
&r>8.
\end{cases}
\]
This function is positive and satisfies
\[
\Phi(r)\geq r,\qquad r\geq8.
\]
For every $r\geq8$, it holds
\[
\|w_1(0)\|_{L^{2r}}^2
\leq Cr\|w_1(0)\|_{H^1}^2,
\]
where we have used the sharp two-dimensional Sobolev inequality (see, e.g.,
inequality (3) on page 206 of Lieb--Loss \cite{Liebl})
\[\|f\|_{L^{m}}\leq C\sqrt{m}\|f\|_{H^1},\quad \forall\,m\geq 2.\]
Since $\Phi(r)\geq r$ for $r\geq8$, we obtain
\[
M(r,0)\leq C_0\Phi(r),
\qquad r\geq8.
\]
For $2\leq r\leq8$, the same bound follows by interpolation
between the $L^2$ and $L^{16}$ norms. Thus
\[
M(r,0)\leq C_0\Phi(r),
\qquad r\geq2.
\]

We first note that the estimates derived above imply
\[
\sup_{0\leq t\leq T}M(r,t)\leq C_T,
\qquad 2\leq r\leq8.
\]
Indeed, this follows from the uniform $L^{16}$ estimate
for the horizontal components and interpolation.

For $R\geq8$, we define
\[
S_R(t)=
\sup_{2\leq r\leq R}
\frac{M(r,t)}{\Phi(r)}.
\]
For $8\leq r\leq R$, integrating
\eqref{eaxnm998} and using
$\Phi(r)=r\Phi(\log r)$, we get
\[
\begin{aligned}
\frac{M(r,t)}{\Phi(r)}
&\leq
\frac{M(r,0)}{\Phi(r)}
+
C\int_0^tD(\tau)^2
\frac{M(\log r,\tau)}{\Phi(\log r)}
\,\mathrm d\tau\\
&\leq
C_0+
C\int_0^tD(\tau)^2S_R(\tau)\,\mathrm d\tau,
\end{aligned}
\]
where we have used
\[
2\leq\log r\leq r\leq R,
\qquad r\geq8.
\]
For $2\leq r\leq8$, the preceding fixed-exponent
estimates give the same type of bound. Taking the supremum
over $2\leq r\leq R$, we obtain
\[
S_R(t)
\leq
C_T+
C\int_0^tD(\tau)^2S_R(\tau)\,\mathrm d\tau.
\]
By Gronwall's inequality,
\[
S_R(t)
\leq
C_T\exp\left(
C\int_0^tD(\tau)^2\,\mathrm d\tau
\right).
\]
The basic energy inequality implies that the right-hand side
is bounded independently of $R$. Letting $R\to\infty$,
we conclude that
\begin{equation}\label{eytfyy289}
M(r,t)\leq C_T\Phi(r),
\qquad r\geq2,\quad 0\leq t\leq T.
\end{equation}

We next verify that
\[
\int_8^\infty\frac{\mathrm dr}{\Phi(r)}=\infty.
\]
Suppose, for contradiction, that this integral is finite.
Making the change of variables $r=e^s$, we obtain
\[
\begin{aligned}
\int_8^\infty\frac{\mathrm dr}{\Phi(r)}
&=
\int_{\log8}^\infty
\frac{e^s}{\Phi(e^s)}\,\mathrm ds\\
&=
\int_{\log8}^\infty
\frac{e^s}{e^s\Phi(s)}\,\mathrm ds\\
&=
\int_{\log8}^\infty
\frac{\mathrm ds}{\Phi(s)}.
\end{aligned}
\]
Splitting the last integral at $s=8$, we find
\[
\int_{\log8}^\infty\frac{\mathrm ds}{\Phi(s)}
=
\int_{\log8}^8\frac{\mathrm ds}{\Phi(s)}
+
\int_8^\infty\frac{\mathrm ds}{\Phi(s)}.
\]
The last integral is exactly the original integral.
Therefore, its finiteness would imply
\[
0=
\int_{\log8}^8\frac{\mathrm ds}{\Phi(s)},
\]
which is impossible because $\Phi$ is positive.
Consequently, we must have
\begin{equation}\label{ehklpq649}
\int_8^\infty\frac{\mathrm dr}{\Phi(r)}
=\infty.
\end{equation}
By Lemma~\ref{lem:local-existence}, we have
\[
\begin{aligned}
&\frac{\mathrm d}{\mathrm dt}
\bigl(\|u(t)\|_{H^1}^2+\|b(t)\|_{H^1}^2\bigr)
+\|\partial_xu(t)\|_{H^1}^2
+\|\partial_xb(t)\|_{H^1}^2\\
& \leq
C\bigl(\|u_1(t)\|_{L^\infty}^2
+\|b_1(t)\|_{L^\infty}^2\bigr)
\bigl(\|u(t)\|_{H^1}^2+\|b(t)\|_{H^1}^2\bigr).
\end{aligned}
\]
Recalling that \(w^\pm=u\pm b\), we derive
\[
\|w(t)\|_{H^1}^2
=2\bigl(\|u(t)\|_{H^1}^2+\|b(t)\|_{H^1}^2\bigr),
\qquad
\|\partial_xw(t)\|_{H^1}^2
=2\bigl(\|\partial_xu(t)\|_{H^1}^2
+\|\partial_xb(t)\|_{H^1}^2\bigr).
\]
Consequently, in view of the definitions of \(D(t)\), \(Y(t)\), and \(Z(t)\), and the equivalence
\[
\|w_1(t)\|_{L^\infty}^2
\approx
\|u_1(t)\|_{L^\infty}^2
+\|b_1(t)\|_{L^\infty}^2,
\]
we thus conclude
\begin{equation}\label{adhnm88tr}
\frac{\mathrm d}{\mathrm dt}Y(t)+cZ(t)
\leq
C\bigl(D(t)^2+\|w_1(t)\|_{L^\infty}^2\bigr)Y(t).
\end{equation}
To handle the term $\|w_1(t)\|_{L^\infty}$, we establish the following anisotropic interpolation inequality
\begin{equation}\label{sdvbx657}
[f]_{\dot C^{1/2}}
\leq
C\|\partial_x f\|_{L_y^\infty L_x^2}
+
C\|\partial_y f\|_{L_x^\infty L_y^2},
\end{equation}
where $f=w_1^\pm$.
Indeed, let $P=(x_1,y_1)$ and $Q=(x_2,y_2)$ be
arbitrary points in $\mathbb R^2$. By the triangle inequality,
\begin{align*}
 |f(x_1,y_1)-f(x_2,y_2)| \leq
|f(x_1,y_1)-f(x_2,y_1)|
+
|f(x_2,y_1)-f(x_2,y_2)|.
\end{align*}
For the horizontal difference, in light of the fundamental theorem
of calculus and the Cauchy--Schwarz inequality, we get
\begin{align*}
 |f(x_1,y_1)-f(x_2,y_1)|
&=\left|
\int_{x_2}^{x_1}\partial_x f(x,y_1)\,\mathrm dx\right|\\
&\leq
|x_1-x_2|^{1/2}
\left(
\int_{\mathbb R}|\partial_x f(x,y_1)|^2
\,\mathrm dx
\right)^{1/2}\\
&\leq
|x_1-x_2|^{1/2}
\|\partial_x f\|_{L_y^\infty L_x^2}.
\end{align*}
Similarly, for the vertical difference, we obtain
\begin{align*}
 |f(x_2,y_1)-f(x_2,y_2)|
&\leq\left|
\int_{y_2}^{y_1} \partial_y f(x_2,y) \,\mathrm dy\right|\\
&\leq
|y_1-y_2|^{1/2}
\left(
\int_{\mathbb R}|\partial_y f(x_2,y)|^2
\,\mathrm dy
\right)^{1/2}\\
&\leq
|y_1-y_2|^{1/2}
\|\partial_y f\|_{L_x^\infty L_y^2}.
\end{align*}
Consequently, it holds
\begin{align*}
 |f(P)-f(Q)|
&\leq
\left(
\|\partial_x f\|_{L_y^\infty L_x^2}
+
\|\partial_y f\|_{L_x^\infty L_y^2}
\right)
|P-Q|^{1/2}.
\end{align*}
Taking the supremum over all distinct $P,Q\in\mathbb R^2$
proves \eqref{sdvbx657}.
Using the one-dimensional interpolation, we obtain
\begin{align*}
\|\partial_x f\|_{L_y^\infty L_x^2}
 \leq
C\|\partial_x f\|_{L^2}^{\frac{1}{2}}
\|\partial_y\partial_x f\|_{L^2}^{\frac{1}{2}} \leq
C\left(\|\partial_x f\|_{L^2}^2
+
\|\partial_y\partial_x f\|_{L^2}^2\right)^{\frac{1}{2}},
\end{align*}
\begin{align*}
\|\partial_y f\|_{L_x^\infty L_y^2}
 \leq
C\|\partial_y f\|_{L^2}^{\frac{1}{2}}
\|\partial_x\partial_y f\|_{L^2} ^{\frac{1}{2}}
 \leq
C\left(\|\partial_y f\|_{L^2}^2
+
\|\partial_x\partial_y f\|_{L^2}^2\right)^{\frac{1}{2}}.
\end{align*}
Adding these two estimates implies
\begin{align*}
 \|\partial_x f\|_{L_y^\infty L_x^2}^2
+
\|\partial_y f\|_{L_x^\infty L_y^2}^2  \leq
C\left(
\|\nabla f\|_{L^2}^2
+
\|\partial_x\nabla f\|_{L^2}^2
\right).
\end{align*}
Therefore, combining this estimate with
\eqref{sdvbx657}, we conclude that
\begin{equation*}
[f]_{\dot C^{1/2}}
\leq
C\left(
\|\nabla f\|_{L^2}^2
+
\|\partial_x\nabla f\|_{L^2}^2
\right)^{1/2},
\end{equation*}
which implies
\begin{equation} \label{asc298}
[f]_{\dot C^{1/2}}
\leq C(Y+Z)^{1/2}.
\end{equation}
Making use of \eqref{asc298}, we obtain
\begin{align*}
 \norm f_{L^{\infty}}
   \le C\|f\|_{L^{2r}}^{r/(r+2)}[f]_{\dot{C}^{1/2}}^{2/(r+2)} \le C\|f\|_{L^{2r}}^{r/(r+2)}(Y+Z)^{1/(r+2)}.
\end{align*}
We thus derive
\begin{equation}\label{dftynj994}
 \norm{w_1}_\infty^2
   \le C M(r,t)^{r/(r+2)}(Y+Z)^{2/(r+2)}.
\end{equation}
Combining \eqref{dftynj994} with \eqref{adhnm88tr} and using Young's inequality, we obtain
\begin{equation} \label{dftysr8264}
\frac{\mathrm d}{\mathrm dt}Y(t)+c Z
    \le C (1+D^2)Y+C  M(r,t)Y^{1+2/r},\qquad r\ge8 .
\end{equation}
We choose
\[
r(t)=\max\{8,\log Y(t)\}.
\]
By the definition of \(r(t)\), we have
\[
Y(t)^{2/r(t)}\leq e^2.
\]
Recalling \eqref{eytfyy289}, we obtain
\begin{equation}\label{zxvy641}
\frac{\mathrm d}{\mathrm dt}Y(t)
\leq
C (1+D^2)Y
+C \Phi(\max\{8,\log Y\})Y.
\end{equation}
To proceed, we define
\[
\Psi(s)
\triangleq
\int_0^s
\frac{d\tau}{\Phi(\max\{8,\tau\})},
\]
which implies
\[
\Psi'(s)
=
\frac{1}{\Phi(\max\{8,s\})}.
\]
By the chain rule,
\[
\frac{d}{dt}\Psi(\log Y(t))
=
\frac{Y'(t)}
{Y(t)\Phi(\max\{8,\log Y(t)\})}.
\]
Making use of \eqref{zxvy641} yields
\[
\frac{d}{dt}\Psi(\log Y(t))
\leq C(1+D(t)^2).
\]
Integrating with respect to time, we obtain
\[
\int_{\log Y(0)}^{\log Y(t)}
\frac{ds}{\Phi(\max\{8,s\})}
\leq
C \int_0^t(1+D(\tau)^2)\,d\tau.
\]
The right-hand side is bounded on every finite time
interval. On the other hand,
\eqref{ehklpq649} shows that
\[
\Psi(s)\longrightarrow\infty
\qquad\text{as }s\longrightarrow\infty.
\]
It follows that $\log Y(t)$, and hence $Y(t)$, remains
bounded on every finite time interval.
Coming back to \eqref{dftysr8264} yields
\begin{equation}\label{sdnmopf}
\sup_{0\leq t\leq T}Y(t)\leq C_T,
\qquad
\int_0^T Z(t)\,\mathrm dt\leq C_T.
\end{equation}

We finally verify the time-integrability condition needed
for the continuation argument. Using \eqref{asqxgh57}, we obtain
\[
\|w_1(t)\|_{L^\infty}^2
\leq
C\|w_1\|_{H^{1}}^{3/2}
\|\partial_x w_1\|_{H^1}^{1/2}.
\]
Consequently, it follows from \eqref{sdnmopf} that
\[
\begin{aligned}
\int_0^T\|w_1(t)\|_{L^\infty}^2\,\mathrm dt
&\leq
C_T\int_0^TY(t)^{3/4}\big(Y(t)+Z(t)\big)^{1/4}\,\mathrm dt\\
&\leq C_T+C_T\int_0^TZ(t)^{1/4}\,\mathrm dt\\
&\leq
C_T+C_T
\left(\int_0^TZ(t)\,\mathrm dt\right)^{1/4}
\\
&\leq C_T,
\end{aligned}
\]
which implies
\begin{equation}\label{ast7499e}
\int_0^T
\bigl(
\|u_1(t)\|_{L^\infty}^2
+\|b_1(t)\|_{L^\infty}^2
\bigr)\,\mathrm dt
<\infty.
\end{equation}
Let \(T^*\in(0,\infty]\) be the maximal existence time of the strong solution. Suppose, for contradiction, that \(T^*<\infty\). The a priori estimates established above, in particular \eqref{ast7499e}, imply that
\[
\sup_{0\leq t<T^*}(\|u(t)\|_{H^1}^2+\|b(t)\|_{H^1}^2)
+
\int_0^{T^*}
\left(
\|u_1(t)\|_{L^\infty}^2
+\|b_1(t)\|_{L^\infty}^2
\right)\,\mathrm dt
\leq C(T^*),
\]
where \(C(T^*)\) is finite and depends only on the initial data and \(T^*\). Consequently, the solution satisfies the continuation criterion established in Lemma \ref{lem:local-existence}. It can therefore be extended beyond \(T^*\), contradicting the maximality of \(T^*\). Hence \(T^*=\infty\), and the strong solution exists globally in time.

To prove uniqueness, let $(u, b, p)$ and $(\widetilde{u}, \widetilde{b}, \widetilde{p})$ be two
solutions of the system (\ref{MHD}) with the same initial data.
Thus the difference
$$\delta u=u-\widetilde{u},\quad \delta b=b-\widetilde{b},\quad \delta p=p-\widetilde{p},$$
satisfies
\begin{align}\label{t335}
\partial_{t}\delta u+(u\cdot\nabla)\delta u+(\delta u\cdot \nabla )\widetilde{u}-\partial_{xx}\delta u=-\nabla \delta p+(b\cdot\nabla)\delta b+(\delta b\cdot\nabla)\widetilde{b},
\end{align}
\begin{align}\label{t336}
\partial_{t}\delta b+(u\cdot\nabla)\delta b+(\delta u\cdot \nabla )\widetilde{b}-\partial_{xx}\delta b=(b\cdot\nabla)\delta u+(\delta b\cdot\nabla )\widetilde{u}.
\end{align}
Adding the inner products of (\ref{t335}) with $\delta u$ and of
(\ref{t336}) with $\delta b$ and integrating by parts, we show that
\begin{align}\label{t337}
& \frac{1}{2}\frac{d}{dt}(\|\delta u(t)\|_{L^{2}}^{2}+\|\delta b(t)\|_{L^{2}}^{2})+\|\partial_{x}\delta u\|_{L^{2}}^{2}+\|\partial_{x}\delta b\|_{L^{2}}^{2}\nonumber\\
&\leq  -\int_{\mathbb R^2}(\delta u\cdot \nabla )\widetilde{u}\cdot \delta u\,\mathrm dx\,\mathrm dy- \int_{\mathbb R^2}(\delta u\cdot \nabla )\widetilde{b}\cdot \delta b\,\mathrm dx\,\mathrm dy+\int_{\mathbb R^2}(\delta b\cdot \nabla )\widetilde{b}\cdot \delta u\,\mathrm dx\,\mathrm dy\nonumber\\&\quad+\int_{\mathbb R^2}(\delta b\cdot \nabla )\widetilde{u}\cdot \delta b\,\mathrm dx\,\mathrm dy,
\end{align}
where we have used the identity
\[\int_{\mathbb R^2}(b\cdot \nabla )\delta b\cdot \delta u\,\mathrm dx\,\mathrm dy
+\int_{\mathbb R^2}(b\cdot \nabla )\delta u\cdot \delta b\,\mathrm dx\,\mathrm dy=0.\]
Due to $\nabla\cdot \delta u=0$, we have
\begin{align}\label{sdc12e}
-\int_{\mathbb R^2}(\delta u\cdot \nabla )\widetilde{u}\cdot \delta u\,\mathrm dx\,\mathrm dy=&\int_{\mathbb R^2}(\delta u\cdot \nabla )\delta u\cdot \widetilde{u}\,\mathrm dx\,\mathrm dy\nonumber\\=&\int_{\mathbb R^2}\delta u_{1}\partial_{x}\delta u_{1} \widetilde{u}_{1}\,\mathrm dx\,\mathrm dy+
\int_{\mathbb R^2}\delta u_{1}\partial_{x}\delta u_{2} \widetilde{u}_{2}\,\mathrm dx\,\mathrm dy\nonumber\\&+\int_{\mathbb R^2}\delta u_{2}\partial_{y}\delta u_{1} \widetilde{u}_{1}\,\mathrm dx\,\mathrm dy+\int_{\mathbb R^2}\delta u_{2}\partial_{y}\delta u_{2} \widetilde{u}_{2}\,\mathrm dx\,\mathrm dy
\nonumber\\ \triangleq & U_{1}+U_{2}+U_{3}+U_{4}.
\end{align}
The first term can be easily bounded by
\begin{align}
|U_{1}|&\leq C \|\widetilde{u}_{1}\|_{L^{\infty}} \|\delta u\|_{L^2}
\|\partial_{x}\delta u\|_{L^2}\nonumber\\
&\leq \frac{1}{20}\|\partial_{x}\delta u\|_{L^{2}}^{2}+C \|\widetilde{u}_{1}\|_{L^{\infty}}^{2}\|\delta u\|_{L^2}^{2}.\nonumber
\end{align}
Now let us recall the following anisotropic Sobolev inequality (see \cite{CW})
\begin{equation} \label{qtri}
\int_{\mathbb R^2}| f \, g\, h|  \;dxdy
\leq C \|f\|_{L^2} \; \|g\|_{L^2}^{\frac12}   \; \|\partial_{y}g\|_{L^2}^{\frac12}   \; \|h\|_{L^2}^{\frac12}
\; \| \partial_{x}h\|_{L^2}^{\frac12}.
\end{equation}
Making use of \eqref{qtri}, we conclude
\begin{align}
|U_{2}|&\leq C \|\partial_{x}\delta u_{2}\|_{L^2}   \|\delta u_{1}\|_{L^2}^{\frac12}    \|\partial_{x}\delta u_{1}\|_{L^2}^{\frac12}  \|\widetilde{u}_{2}\|_{L^2}^{\frac12}
 \| \partial_{y}\widetilde{u}_{2}\|_{L^2}^{\frac12}\nonumber\\
&\leq C \|\partial_{x}\delta u \|_{L^2}^{\frac{3}{2}} \|\delta u\|_{L^2}^{\frac12}  \|\widetilde{u}\|_{H^1} \nonumber\\
&\leq \frac{1}{20}\|\partial_{x}\delta u\|_{L^{2}}^{2}+C \|\widetilde{u}\|_{H^1}^{4}\|\delta u\|_{L^2}^{2}.\nonumber
\end{align}
Regarding $U_{3}$, one derives
\begin{align}
 |U_{3}| &=\left|-\int_{\mathbb R^2}\partial_{y}\delta u_{2}\delta u_{1} \widetilde{u}_{1}\,\mathrm dx\,\mathrm dy-\int_{\mathbb R^2}\delta u_{2}\delta u_{1} \partial_{y}\widetilde{u}_{1}\,\mathrm dx\,\mathrm dy \right|
  \nonumber\\
&=\left|\int_{\mathbb R^2}\partial_{x}\delta u_{1}\delta u_{1} \widetilde{u}_{1}\,\mathrm dx\,\mathrm dy-\int_{\mathbb R^2}\delta u_{2}\delta u_{1} \partial_{y}\widetilde{u}_{1}\,\mathrm dx\,\mathrm dy\right|\nonumber\\
& \leq C \|\widetilde{u}_{1}\|_{L^{\infty}} \|\delta u\|_{L^2}
\|\partial_{x}\delta u\|_{L^2}+C\|\partial_{y}\widetilde{u}_{1}\|_{L^2}   \|\delta u_{1}\|_{L^2}^{\frac12} \|\partial_{x}\delta u_{1}\|_{L^2}^{\frac12} \|\delta u_{2}\|_{L^2}^{\frac12}  \|\partial_{y}\delta u_{2}\|_{L^2}^{\frac12}\nonumber\\
& \leq C \|\widetilde{u}_{1}\|_{L^{\infty}} \|\delta u\|_{L^2}
\|\partial_{x}\delta u\|_{L^2}+C\|\widetilde{u}\|_{H^1}\|\delta u\|_{L^2}\|\partial_{x}\delta u_{1}\|_{L^2} \nonumber\\
&\leq \frac{1}{20}\|\partial_{x}\delta u\|_{L^{2}}^{2}+C \|\widetilde{u}_{1}\|_{L^{\infty}}^{2}\|\delta u\|_{L^2}^{2}+C \|\widetilde{u}\|_{H^1}^{2}\|\delta u\|_{L^2}^{2}.\nonumber
\end{align}
Finally, we also get
\begin{align}
 |U_{4}| &=\left|-\int_{\mathbb R^2}\delta u_{2}\partial_{x}\delta u_{1} \widetilde{u}_{2}\,\mathrm dx\,\mathrm dy \right|
  \nonumber\\
&\leq C \|\partial_{x}\delta u_{1} \|_{L^2}   \|\delta u_{2}\|_{L^2}^{\frac12}    \|\partial_{x}\delta u_{2}\|_{L^2}^{\frac12}  \|\widetilde{u}_{2}\|_{L^2}^{\frac12}
 \| \partial_{y}\widetilde{u}_{2}\|_{L^2}^{\frac12}\nonumber\\
&\leq C \|\partial_{x}\delta u \|_{L^2}^{\frac{3}{2}} \|\delta u\|_{L^2}^{\frac12}  \|\widetilde{u}\|_{H^1} \nonumber\\
&\leq \frac{1}{20}\|\partial_{x}\delta u\|_{L^{2}}^{2}+C \|\widetilde{u}\|_{H^1}^{4}\|\delta u\|_{L^2}^{2}.\nonumber
\end{align}
Combining the above estimates in \eqref{sdc12e} gives
\begin{align}
\left|-\int_{\mathbb R^2}(\delta u\cdot \nabla )\widetilde{u}\cdot \delta u\,\mathrm dx\,\mathrm dy\right|\leq \frac{1}{5}\|\partial_{x}\delta u\|_{L^{2}}^{2}+C(1+\|\widetilde{u}_{1}\|_{L^{\infty}}^{2}+ \|\widetilde{u}\|_{H^1}^{4})\|\delta u\|_{L^2}^{2}.\nonumber
\end{align}
Repeating the above anisotropic estimates and using the divergence-free conditions, we obtain
\begin{align}
&\left|-\int_{\mathbb R^2}(\delta u\cdot\nabla)\widetilde b\cdot\delta b\,\mathrm dx\,\mathrm dy\right|\nonumber\\
&\quad\leq \frac{1}{20}\|\partial_x\delta u\|_{L^2}^2
+\frac{1}{20}\|\partial_x\delta b\|_{L^2}^2
+C\big(1+\|\widetilde b_1\|_{L^\infty}^2
+\|\widetilde b\|_{H^1}^4\big)
\big(\|\delta u\|_{L^2}^2+\|\delta b\|_{L^2}^2\big),
\nonumber\\
&\left|\int_{\mathbb R^2}(\delta b\cdot\nabla)\widetilde b\cdot\delta u\,\mathrm dx\,\mathrm dy\right|\nonumber\\
&\quad\leq \frac{1}{20}\|\partial_x\delta u\|_{L^2}^2
+\frac{1}{20}\|\partial_x\delta b\|_{L^2}^2
+C\big(1+\|\widetilde b_1\|_{L^\infty}^2
+\|\widetilde b\|_{H^1}^4\big)
\big(\|\delta u\|_{L^2}^2+\|\delta b\|_{L^2}^2\big),
\nonumber\\
&\left|\int_{\mathbb R^2}(\delta b\cdot\nabla)\widetilde u\cdot\delta b\,\mathrm dx\,\mathrm dy\right|\nonumber\\
&\quad\leq \frac{1}{20}\|\partial_x\delta b\|_{L^2}^2
+C\big(1+\|\widetilde u_1\|_{L^\infty}^2
+\|\widetilde u\|_{H^1}^4\big)
\|\delta b\|_{L^2}^2,\nonumber 
\end{align}
where we have used the same componentwise decomposition as in \eqref{sdc12e}, together with the anisotropic Sobolev inequality \eqref{qtri} and Young's inequality.
Combining the above estimates, we arrive at
\begin{align}\frac{d}{dt}(\|\delta u(t)\|_{L^{2}}^{2}+\|\delta b(t)\|_{L^{2}}^{2})+\|\partial_{x}\delta u\|_{L^{2}}^{2}+\|\partial_{x}\delta b\|_{L^{2}}^{2}\leq CK(t)(\|\delta u\|_{L^2}^{2}+\|\delta b\|_{L^2}^{2}),\nonumber
\end{align}
where $K(t)\in L^{1}[0,T]$ is given by
\begin{align}
K(t)\triangleq(1+\|\widetilde{u}_{1}\|_{L^{\infty}}^{2}+\|u_{1}\|_{L^{\infty}}^{2}
+\|\widetilde{b}_{1}\|_{L^{\infty}}^{2}+\|b_{1}\|_{L^{\infty}}^{2}+ \|\widetilde{u}\|_{H^1}^{4}+ \|u\|_{H^1}^{4}+  \|\widetilde{b}\|_{H^1}^{4}+ \|b\|_{H^1}^{4})(t).\nonumber
\end{align}
Recalling that $\|\delta u(0)\|_{L^{2}}= \|\delta b(0)\|_{L^{2}}=0$, Gronwall's inequality implies that
$$\|\delta u(t)\|_{L^{2}}^{2}+\|\delta b(t)\|_{L^{2}}^{2}\equiv 0,\quad \forall\,t\in [0,T].$$
Thus, uniqueness follows immediately, and the proof of Theorem \ref{Thm1} is complete.
\end{proof}

\appendix

\section{Proof of the propagation of the higher Sobolev regularity}\label{AppendixA}
Throughout this appendix, we fix $s>1$ and assume that
$(u_0,b_0)\in H^s(\mathbb R^2)\times H^s(\mathbb R^2)$. The following estimates are first derived for
sufficiently smooth solutions. The corresponding
bounds for general $H^s$ solutions follow by a
standard approximation argument.
Now applying $\Lambda^{s}$ to the system \eqref{MHD} and taking the
$L^{2}$ inner product with $\Lambda^{s}u$ and $\Lambda^{s}b$
respectively, adding them up, we can get
\begin{align}\label{dgh8A1}
&\frac{1}{2}\frac{d}{dt}(\|\Lambda^{s}u(t)\|_{L^{2}}^{2}
+\|\Lambda^{s}b(t)\|_{L^{2}}^{2})+\|\Lambda^{s}\partial_{x}
u\|_{L^{2}}^{2}+\|\Lambda^{s}\partial_{x}b \|_{L^{2}}^{2}\nonumber\\
&= -\int_{\mathbb{R}^{2}}{\Lambda^{s}(u\cdot\nabla u)\cdot
\Lambda^{s}u\,\mathrm dx\,\mathrm dy}- \int_{\mathbb{R}^{2}}{\Lambda^{s}(u\cdot\nabla b)\cdot
\Lambda^{s}b\,\mathrm dx\,\mathrm dy}\nonumber\\
&\quad+\int_{\mathbb{R}^{2}}{\Lambda^{s}(
b\cdot\nabla b)\cdot
\Lambda^{s}u\,\mathrm dx\,\mathrm dy}+\int_{\mathbb{R}^{2}}{\Lambda^{s}(
b\cdot\nabla u)\cdot
\Lambda^{s}b\,\mathrm dx\,\mathrm dy}\nonumber\\
&\triangleq  \Gamma_{1}+\Gamma_{2}+\Gamma_{3}+\Gamma_{4}.
\end{align}
For simplicity, we still use the notation $\partial_{1}=\partial_{x}$ and $\partial_{2}=\partial_{y}$.
Using the divergence-free condition $\nabla\cdot u=0$,
we rewrite $\Gamma_1$ as
\begin{align}\label{dgh8A2}
\Gamma_{1}=&-\int_{\mathbb{R}^{2}}{\Lambda^{s}(u_{i}\partial_{i}u_{j})
\Lambda^{s}u_{j}\,\mathrm dx\,\mathrm dy}\nonumber\\=&-\int_{\mathbb{R}^{2}}{\Lambda^{s}\partial_{i}
(u_{i}u_{j})
\Lambda^{s}u_{j}\,\mathrm dx\,\mathrm dy}\nonumber\\=&-\int_{\mathbb{R}^{2}}{\Lambda^{s}\partial_{1}
(u_{1}u_{1})
\Lambda^{s}u_{1}\,dx\,\mathrm dy
}-\int_{\mathbb{R}^{2}}{\Lambda^{s}\partial_{1}
(u_{1}u_{2})
\Lambda^{s}u_{2}\,\mathrm dx\,\mathrm dy}-\int_{\mathbb{R}^{2}}{\Lambda^{s}\partial_{2}
(u_{2}u_{2})
\Lambda^{s}u_{2}\,\mathrm dx\,\mathrm dy}\nonumber\\&-\int_{\mathbb{R}^{2}}{\Lambda^{s}\partial_{2}
(u_{1}u_{2})
\Lambda^{s}u_{1}\,\mathrm dx\,\mathrm dy}\nonumber\\=&\underbrace{\int_{\mathbb{R}^{2}}{\Lambda^{s}
(u_{1}u_{1})
\Lambda^{s}\partial_{1}u_{1}\,\mathrm dx\,\mathrm dy}+\int_{\mathbb{R}^{2}}{\Lambda^{s}
(u_{1}u_{2})
\Lambda^{s}\partial_{1}u_{2}\,\mathrm dx\,\mathrm dy}-\int_{\mathbb{R}^{2}}{\Lambda^{s}
(u_{2}u_{2})
\Lambda^{s}\partial_{1}u_{1}\,\mathrm dx\,\mathrm dy}}_{\Gamma_{11}}\nonumber\\&\underbrace{-\int_{\mathbb{R}^{2}}{\Lambda^{s}\partial_{2}
(u_{1}u_{2})
\Lambda^{s}u_{1}\,\mathrm dx\,\mathrm dy}}_{\Gamma_{12}}
\end{align}
We recall the classical Kato--Ponce
product and commutator estimates (see, e.g., \cite{KatoPcpam})
\begin{align}\label{dgh8A4}\|\Lambda^{s}(f g)\|_{L^{p}}\leq C(\| f\|_{L^{p_{1}}}
\|\Lambda^{s}g\|_{L^{p_{2}}}+\|\Lambda^{s}f\|_{L^{p_{3}}}\|g\|_{L^{p_{4}}})
\end{align}
 \begin{align}\label{dgh8A3}\|[\Lambda^{s}, f]g\|_{L^{p}}\leq C(\|\nabla
f\|_{L^{p_{1}}}\|\Lambda^{s-1}g\|_{L^{p_{2}}}+\|\Lambda^{s}f\|_{L^{p_{3}}}\|g\|_{L^{p_{4}}}),
\end{align}
with $p_{1}, p_{4}\in(1, \infty]$ and $p_{2}, p_{3}\in(1, \infty)$ such that
$$\frac{1}{p}=\frac{1}{p_{1}}+\frac{1}{p_{2}}=\frac{1}{p_{3}}+\frac{1}{p_{4}}.$$
By the product estimate \eqref{dgh8A4}, we have
\begin{align}
\Gamma_{11}&\leq \|\Lambda^{s}(uu)\|_{L^{2}}\|\Lambda^{s}\partial_{x}
u\|_{L^{2}}\nonumber\\&\leq C\|u\|_{L^{\infty}}\|\Lambda^{s}u\|_{L^{2}}\|\Lambda^{s}\partial_{x}
u\|_{L^{2}}\nonumber\\
&\leq \frac{1}{20}\|\Lambda^{s}\partial_{x}
u\|_{L^{2}}^{2}+C\|u\|_{L^{\infty}}^{2}\|\Lambda^{s}u\|_{L^{2}}^{2}.\nonumber
\end{align}
To estimate $\Gamma_{12}$, we use a commutator
estimate and rewrite it as
\begin{align}
\Gamma_{12}&=-\int_{\mathbb{R}^{2}}{[\Lambda^{s}\partial_{2},
u_{2}]u_{1}\,
\Lambda^{s}u_{1}\,\mathrm dx\,\mathrm dy}-\int_{\mathbb{R}^{2}}{
u_{2}\partial_{2}\Lambda^{s}u_{1}\,
\Lambda^{s}u_{1}\,\mathrm dx\,\mathrm dy}\nonumber\\
&=-\int_{\mathbb{R}^{2}}{[\Lambda^{s}\partial_{2},
u_{2}]u_{1}\,
\Lambda^{s}u_{1}\,\mathrm dx\,\mathrm dy}+\frac{1}{2}\int_{\mathbb{R}^{2}}{
\partial_{2}u_{2}\Lambda^{s}u_{1}\,
\Lambda^{s}u_{1}\,\mathrm dx\,\mathrm dy}\nonumber\\
&=-\int_{\mathbb{R}^{2}}{[\Lambda^{s}\partial_{2},
u_{2}]u_{1}\,
\Lambda^{s}u_{1}\,\mathrm dx\,\mathrm dy}-\frac{1}{2}\int_{\mathbb{R}^{2}}{
\partial_{1}u_{1}\Lambda^{s}u_{1}\,
\Lambda^{s}u_{1}\,\mathrm dx\,\mathrm dy}\nonumber\\
&=-\int_{\mathbb{R}^{2}}{[\Lambda^{s}\partial_{2},
u_{2}]u_{1}\,
\Lambda^{s}u_{1}\,\mathrm dx\,\mathrm dy}+ \int_{\mathbb{R}^{2}}{
u_{1}\Lambda^{s}u_{1}\,
\Lambda^{s}\partial_{1}u_{1}\,\mathrm dx\,\mathrm dy}.\nonumber
\end{align}
Applying the same argument as in the proof of \eqref{dgh8A3}, we conclude (see, e.g.,  \cite[Corollary 5.4]{LidRMI})
 \begin{align} \|[\Lambda^{s}\partial_{2}, f]g\|_{L^{p}}\leq C(\|\nabla
f\|_{L^{p_{1}}}\|\Lambda^{s}g\|_{L^{p_{2}}}+\|\Lambda^{s+1}f\|_{L^{p_{3}}}
\|g\|_{L^{p_{4}}}),\nonumber
\end{align}
which ensures
\begin{align}
\left|-\int_{\mathbb{R}^{2}}{[\Lambda^{s}\partial_{2},
u_{2}]u_{1}\,
\Lambda^{s}u_{1}\,\mathrm dx\,\mathrm dy}\right|&\leq C\|[\Lambda^{s}\partial_{2},
u_{2}]u_{1}\|_{L^{2}}\|\Lambda^{s}u_{1}\|_{L^{2}}\nonumber\\
&\leq C(\|\nabla
u_{2}\|_{L^{\infty}}\|\Lambda^{s}u_{1}\|_{L^{2}}+\|\Lambda^{s+1}u_{2}\|_{L^{2}}
\|u_{1}\|_{L^{\infty}})\|\Lambda^{s}u\|_{L^{2}}
\nonumber\\
&\leq C(\|\nabla
u_{2}\|_{L^{\infty}}\|\Lambda^{s}u\|_{L^{2}}+\|\Lambda^{s}\partial_{x}u\|_{L^{2}}
\|u\|_{L^{\infty}})\|\Lambda^{s}u\|_{L^{2}}\nonumber\\
&\leq \frac{1}{20}\|\Lambda^{s}\partial_{x}
u\|_{L^{2}}^{2}+C(\|\nabla
u_{2}\|_{L^{\infty}}+\|u\|_{L^{\infty}}^{2})\|\Lambda^{s}u\|_{L^{2}}^{2}.\nonumber
\end{align}
Here and in what follows, we use the key observation
\begin{align*}
\|\Lambda^{s+1}u_{2}\|_{L^{2}}&=\|\Lambda^{s}\nabla u_{2}\|_{L^{2}} \\&\leq C(\|\Lambda^{s}\partial_{x}u_{2}\|_{L^{2}}+\|\Lambda^{s}\partial_{y}u_{2}\|_{L^{2}})
\\&=C(\|\Lambda^{s}\partial_{x}u_{2}\|_{L^{2}}+\|\Lambda^{s}\partial_{x}u_{1}\|_{L^{2}})
\\&= C\|\Lambda^{s}\partial_{x}u\|_{L^{2}}.
\end{align*}
Similarly, one has
\begin{align*}
\|\Lambda^{s+1}b_{2}\|_{L^{2}}\leq C\|\Lambda^{s}\partial_{x}b\|_{L^{2}}.
\end{align*}
It is clear that
\begin{align}
\left|\int_{\mathbb{R}^{2}}{
u_{1}\Lambda^{s}u_{1}\,
\Lambda^{s}\partial_{1}u_{1}\,\mathrm dx\,\mathrm dy}\right|
&\leq C\|u\|_{L^{\infty}}\|\Lambda^{s}\partial_{1}u\|_{L^{2}}
\|\Lambda^{s}u\|_{L^{2}}
\nonumber\\
&\leq \frac{1}{20}\|\Lambda^{s}\partial_{x}
u\|_{L^{2}}^{2}+C\|u\|_{L^{\infty}}^{2}\|\Lambda^{s}u\|_{L^{2}}^{2}.\nonumber
\end{align}
Substituting the above estimates into \eqref{dgh8A2} yields
\begin{align}\label{KJHY1}
|\Gamma_{1}|
\leq \frac{1}{10}\|\Lambda^{s}\partial_{x}
u\|_{L^{2}}^{2}+C(\|\nabla
u_{2}\|_{L^{\infty}}+\|u\|_{L^{\infty}}^{2})\|\Lambda^{s}u\|_{L^{2}}^{2}.
\end{align}
A similar argument, together with the product and
commutator estimates above, yields
\begin{align}\label{KJHY2}
\Gamma_{2}=& \int_{\mathbb{R}^{2}}{\Lambda^{s}
(u_{1}b_{1})
\Lambda^{s}\partial_{1}b_{1}\,\mathrm dx\,\mathrm dy}+\int_{\mathbb{R}^{2}}{\Lambda^{s}
(u_{1}b_{2})
\Lambda^{s}\partial_{1}b_{2}\,\mathrm dx\,\mathrm dy}-\int_{\mathbb{R}^{2}}{\Lambda^{s}
(u_{2}b_{2})
\Lambda^{s}\partial_{1}b_{1}\,\mathrm dx\,\mathrm dy} \nonumber\\& -\int_{\mathbb{R}^{2}}{\Lambda^{s}\partial_{2}
(u_{2}b_{1})
\Lambda^{s}b_{1}\,\mathrm dx\,\mathrm dy} \nonumber\\
=& \int_{\mathbb{R}^{2}}{\Lambda^{s}
(u_{1}b_{1})
\Lambda^{s}\partial_{1}b_{1}\,\mathrm dx\,\mathrm dy}+\int_{\mathbb{R}^{2}}{\Lambda^{s}
(u_{1}b_{2})
\Lambda^{s}\partial_{1}b_{2}\,\mathrm dx\,\mathrm dy}-\int_{\mathbb{R}^{2}}{\Lambda^{s}
(u_{2}b_{2})
\Lambda^{s}\partial_{1}b_{1}\,\mathrm dx\,\mathrm dy} \nonumber\\& -\int_{\mathbb{R}^{2}}{[\Lambda^{s}\partial_{2}, u_{2}]b_{1}
\Lambda^{s}b_{1}\,\mathrm dx\,\mathrm dy}+ \int_{\mathbb{R}^{2}}{
u_{1}\Lambda^{s}b_{1}\,
\Lambda^{s}\partial_{1}b_{1}\,\mathrm dx\,\mathrm dy}
\nonumber\\ \leq & C(\|u\|_{L^{\infty}}+\|b\|_{L^{\infty}})(\|\Lambda^{s}u\|_{L^{2}}+\|\Lambda^{s}b\|_{L^{2}})\|\Lambda^{s}\partial_{x}
b\|_{L^{2}}
\nonumber\\&+
C(\|\nabla
u_{2}\|_{L^{\infty}}\|\Lambda^{s}b\|_{L^{2}}+\|\Lambda^{s}\partial_{x}u\|_{L^{2}}
\|b\|_{L^{\infty}})\|\Lambda^{s}b\|_{L^{2}}
\nonumber\\ \leq&
 \frac{1}{10}\|\Lambda^{s}\partial_{x}
u\|_{L^{2}}^{2}+\frac{1}{10}\|\Lambda^{s}\partial_{x}
b\|_{L^{2}}^{2}\nonumber\\&+C(\|\nabla
u_{2}\|_{L^{\infty}}+\|u\|_{L^{\infty}}^{2}+\|b\|_{L^{\infty}}^{2})
(\|\Lambda^{s}u\|_{L^{2}}^{2}+\|\Lambda^{s}b\|_{L^{2}}^{2}).
\end{align}
We next estimate the sum $\Gamma_3+\Gamma_4$.
Using the divergence-free conditions for $u$ and $b$,
we first rewrite $\Gamma_3$ and $\Gamma_4$ as follows
\begin{align}\label{dgh8A5}
\Gamma_{3}=& -\int_{\mathbb{R}^{2}}{\Lambda^{s}
(b_{1}b_{1})
\Lambda^{s}\partial_{1}u_{1}\,\mathrm dx\,\mathrm dy}-\int_{\mathbb{R}^{2}}{\Lambda^{s}
(b_{1}b_{2})
\Lambda^{s}\partial_{1}u_{2}\,\mathrm dx\,\mathrm dy}+\int_{\mathbb{R}^{2}}{\Lambda^{s}
(b_{2}b_{2})
\Lambda^{s}\partial_{1}u_{1}\,\mathrm dx\,\mathrm dy} \nonumber\\& +\int_{\mathbb{R}^{2}}{\Lambda^{s}\partial_{2}
(b_{2}b_{1})
\Lambda^{s}u_{1}\,\mathrm dx\,\mathrm dy} \nonumber\\
=&-\int_{\mathbb{R}^{2}}{\Lambda^{s}
(b_{1}b_{1})
\Lambda^{s}\partial_{1}u_{1}\,\mathrm dx\,\mathrm dy}-\int_{\mathbb{R}^{2}}{\Lambda^{s}
(b_{1}b_{2})
\Lambda^{s}\partial_{1}u_{2}\,\mathrm dx\,\mathrm dy}+\int_{\mathbb{R}^{2}}{\Lambda^{s}
(b_{2}b_{2})
\Lambda^{s}\partial_{1}u_{1}\,\mathrm dx\,\mathrm dy}\nonumber\\& +\int_{\mathbb{R}^{2}}{[\Lambda^{s}\partial_{2}, b_{2}]b_{1}
\Lambda^{s}u_{1}\,\mathrm dx\,\mathrm dy}+\int_{\mathbb{R}^{2}}{
b_{2}\Lambda^{s}\partial_{2}b_{1}\,
\Lambda^{s}u_{1}\,\mathrm dx\,\mathrm dy},
\end{align}
\begin{align}\label{dgh8A6}
\Gamma_{4}=& -\int_{\mathbb{R}^{2}}{\Lambda^{s}
(b_{1}u_{1})
\Lambda^{s}\partial_{1}b_{1}\,\mathrm dx\,\mathrm dy}-\int_{\mathbb{R}^{2}}{\Lambda^{s}
(b_{1}u_{2})
\Lambda^{s}\partial_{1}b_{2}\,\mathrm dx\,\mathrm dy}+\int_{\mathbb{R}^{2}}{\Lambda^{s}
(b_{2}u_{2})
\Lambda^{s}\partial_{1}b_{1}\,\mathrm dx\,\mathrm dy} \nonumber\\& +\int_{\mathbb{R}^{2}}{\Lambda^{s}\partial_{2}
(b_{2}u_{1})
\Lambda^{s}b_{1}\,\mathrm dx\,\mathrm dy} \nonumber\\
=& -\int_{\mathbb{R}^{2}}{\Lambda^{s}
(b_{1}u_{1})
\Lambda^{s}\partial_{1}b_{1}\,\mathrm dx\,\mathrm dy}-\int_{\mathbb{R}^{2}}{\Lambda^{s}
(b_{1}u_{2})
\Lambda^{s}\partial_{1}b_{2}\,\mathrm dx\,\mathrm dy}+\int_{\mathbb{R}^{2}}{\Lambda^{s}
(b_{2}u_{2})
\Lambda^{s}\partial_{1}b_{1}\,\mathrm dx\,\mathrm dy} \nonumber\\& +\int_{\mathbb{R}^{2}}{[\Lambda^{s}\partial_{2}, b_{2}]u_{1}
\Lambda^{s}b_{1}\,\mathrm dx\,\mathrm dy}+ \int_{\mathbb{R}^{2}}{
b_{2}\Lambda^{s}\partial_{2}u_{1}\,
\Lambda^{s}b_{1}\,\mathrm dx\,\mathrm dy}.
\end{align}
Adding \eqref{dgh8A5} and \eqref{dgh8A6} gives
\begin{align}\label{dgh8A7}
\Gamma_{3}+\Gamma_{4}=&-\int_{\mathbb{R}^{2}}{\Lambda^{s}
(b_{1}b_{1})
\Lambda^{s}\partial_{1}u_{1}\,\mathrm dx\,\mathrm dy}-\int_{\mathbb{R}^{2}}{\Lambda^{s}
(b_{1}b_{2})
\Lambda^{s}\partial_{1}u_{2}\,\mathrm dx\,\mathrm dy}+\int_{\mathbb{R}^{2}}{\Lambda^{s}
(b_{2}b_{2})
\Lambda^{s}\partial_{1}u_{1}\,\mathrm dx\,\mathrm dy} \nonumber\\
& -\int_{\mathbb{R}^{2}}{\Lambda^{s}
(b_{1}u_{1})
\Lambda^{s}\partial_{1}b_{1}\,\mathrm dx\,\mathrm dy}-\int_{\mathbb{R}^{2}}{\Lambda^{s}
(b_{1}u_{2})
\Lambda^{s}\partial_{1}b_{2}\,\mathrm dx\,\mathrm dy}+\int_{\mathbb{R}^{2}}{\Lambda^{s}
(b_{2}u_{2})
\Lambda^{s}\partial_{1}b_{1}\,\mathrm dx\,\mathrm dy} \nonumber\\& +\int_{\mathbb{R}^{2}}{[\Lambda^{s}\partial_{2}, b_{2}]u_{1}
\Lambda^{s}b_{1}\,\mathrm dx\,\mathrm dy} +\int_{\mathbb{R}^{2}}{[\Lambda^{s}\partial_{2}, b_{2}]b_{1}
\Lambda^{s}u_{1}\,\mathrm dx\,\mathrm dy}
\nonumber\\&
-\int_{\mathbb{R}^{2}}{
b_{1}\Lambda^{s}\partial_{1}u_{1}\,
\Lambda^{s}b_{1}\,\mathrm dx\,\mathrm dy}-\int_{\mathbb{R}^{2}}{
b_{1}\Lambda^{s}u_{1}\,
\Lambda^{s}\partial_{1}b_{1}\,\mathrm dx\,\mathrm dy},
\end{align}
where we have used the following cancellation identity
\begin{align}
&\int_{\mathbb{R}^{2}}{
b_{2}\Lambda^{s}\partial_{2}b_{1}\,
\Lambda^{s}u_{1}\,\mathrm dx\,\mathrm dy}+\int_{\mathbb{R}^{2}}{
b_{2}\Lambda^{s}\partial_{2}u_{1}\,
\Lambda^{s}b_{1}\,\mathrm dx\,\mathrm dy}\nonumber\\&=\int_{\mathbb{R}^{2}}{
b_{2}\Lambda^{s}\partial_{2}b_{1}\,
\Lambda^{s}u_{1}\,\mathrm dx\,\mathrm dy}-\int_{\mathbb{R}^{2}}{
b_{2}\Lambda^{s}u_{1}\,
\Lambda^{s}\partial_{2}b_{1}\,\mathrm dx\,\mathrm dy}-\int_{\mathbb{R}^{2}}{
\partial_{2}b_{2}\Lambda^{s}u_{1}\,
\Lambda^{s}b_{1}\,\mathrm dx\,\mathrm dy}\nonumber\\&=\int_{\mathbb{R}^{2}}{
\partial_{1}b_{1}\Lambda^{s}u_{1}\,
\Lambda^{s}b_{1}\,\mathrm dx\,\mathrm dy}\nonumber\\&=-\int_{\mathbb{R}^{2}}{
b_{1}\Lambda^{s}\partial_{1}u_{1}\,
\Lambda^{s}b_{1}\,\mathrm dx\,\mathrm dy}-\int_{\mathbb{R}^{2}}{
b_{1}\Lambda^{s}u_{1}\,
\Lambda^{s}\partial_{1}b_{1}\,\mathrm dx\,\mathrm dy}.\nonumber
\end{align}
Applying the same product and commutator estimates
as in the estimate of $\Gamma_2$, we show that
\begin{align}\label{KJHY3}
  |\Gamma_{3}+\Gamma_{4}|\leq & C(\|u\|_{L^{\infty}}+\|b\|_{L^{\infty}})(\|\Lambda^{s}u\|_{L^{2}}
+\|\Lambda^{s}b\|_{L^{2}})(\|\Lambda^{s}\partial_{x}
u\|_{L^{2}}+\|\Lambda^{s}\partial_{x}
b\|_{L^{2}})
\nonumber\\&+
C(\|\nabla
b_{2}\|_{L^{\infty}}\|\Lambda^{s}u\|_{L^{2}}+\|\Lambda^{s}\partial_{x}b\|_{L^{2}}
\|u\|_{L^{\infty}})\|\Lambda^{s}b\|_{L^{2}}
\nonumber\\&+
C(\|\nabla
b_{2}\|_{L^{\infty}}\|\Lambda^{s}b\|_{L^{2}}+\|\Lambda^{s}\partial_{x}b\|_{L^{2}}
\|b\|_{L^{\infty}})\|\Lambda^{s}u\|_{L^{2}}
\nonumber\\ \leq&
 \frac{1}{10}\|\Lambda^{s}\partial_{x}
u\|_{L^{2}}^{2}+\frac{1}{10}\|\Lambda^{s}\partial_{x}
b\|_{L^{2}}^{2}\nonumber\\&+C(\|\nabla
u_{2}\|_{L^{\infty}}+\|\nabla
b_{2}\|_{L^{\infty}}+\|u\|_{L^{\infty}}^{2}+\|b\|_{L^{\infty}}^{2})
(\|\Lambda^{s}u\|_{L^{2}}^{2}+\|\Lambda^{s}b\|_{L^{2}}^{2}).
\end{align}
Putting \eqref{KJHY1}, \eqref{KJHY2} and \eqref{KJHY3} into \eqref{dgh8A1} gives
\begin{align}\label{KJHY4}
& \frac{d}{dt}(\|\Lambda^{s}u(t)\|_{L^{2}}^{2}
+\|\Lambda^{s}b(t)\|_{L^{2}}^{2})+\|\Lambda^{s}\partial_{x}
u\|_{L^{2}}^{2}+\|\Lambda^{s}\partial_{x}b \|_{L^{2}}^{2}\nonumber\\
&\leq C(\|\nabla
u_{2}\|_{L^{\infty}}+\|\nabla
b_{2}\|_{L^{\infty}}+\|u\|_{L^{\infty}}^{2}+\|b\|_{L^{\infty}}^{2})
(\|\Lambda^{s}u\|_{L^{2}}^{2}+\|\Lambda^{s}b\|_{L^{2}}^{2}).
\end{align}
Thanks to the following estimate
\begin{align*}\|\nabla
u_{2}\|_{L^{\infty}}+\|\nabla
b_{2}\|_{L^{\infty}}&\leq\|\partial_{x}
u_{2}\|_{L^{\infty}}+\|\partial_{y}
u_{2}\|_{L^{\infty}}+\|\partial_{x}
b_{2}\|_{L^{\infty}}+\|\partial_{y}
b_{2}\|_{L^{\infty}}\\&=\|\partial_{x}
u_{2}\|_{L^{\infty}}+\|\partial_{x}
u_{1}\|_{L^{\infty}}+\|\partial_{x}
b_{2}\|_{L^{\infty}}+\|\partial_{x}
b_{1}\|_{L^{\infty}}\\&\leq C(\|\partial_{x}
u\|_{L^{\infty}}+\|\partial_{x}
b\|_{L^{\infty}}),
\end{align*}
we deduce from \eqref{KJHY4} that
\begin{align}\label{KJHY5}
& \frac{d}{dt}(\|\Lambda^{s}u(t)\|_{L^{2}}^{2}
+\|\Lambda^{s}b(t)\|_{L^{2}}^{2})+\|\Lambda^{s}\partial_{x}
u\|_{L^{2}}^{2}+\|\Lambda^{s}\partial_{x}b \|_{L^{2}}^{2}\nonumber\\
&\leq C(\|\partial_{x}
u\|_{L^{\infty}}+\|\partial_{x}
b\|_{L^{\infty}}+\|u\|_{L^{\infty}}^{2}+\|b\|_{L^{\infty}}^{2})
(\|\Lambda^{s}u\|_{L^{2}}^{2}+\|\Lambda^{s}b\|_{L^{2}}^{2}).
\end{align}
Recalling the following two-dimensional logarithmic interpolation inequality (see \cite{BWCPDE})
\[\|f\|_{L^{\infty}}\leq C\left(1+\|f\|_{L^{2}}+\|\nabla f\|_{L^{2}}\sqrt{\log (e+\|\Lambda^{\delta}f\|_{L^{2}})}\right),\quad \delta>1,\]
we obtain
\begin{align*}
&\|\partial_{x}
u\|_{L^{\infty}}+\|\partial_{x}
b\|_{L^{\infty}}\\&\leq C\left(1+\|\nabla u\|_{L^{2}}+\|\nabla b\|_{L^{2}}+(\|\partial_{x}
\nabla u\|_{L^{2}}+\|\partial_{x}
\nabla b\|_{L^{2}})\sqrt{\log (e+\|\Lambda^{s}\partial_{x}
u\|_{L^{2}}^{2}+\|\Lambda^{s}\partial_{x}b \|_{L^{2}}^{2})}\right)\\&\leq C\left(1+\|\nabla u\|_{L^{2}}+\|\nabla b\|_{L^{2}}+(\|\partial_{x}
\nabla u\|_{L^{2}}+\|\partial_{x}
\nabla b\|_{L^{2}}) \log (e+\|\Lambda^{s}\partial_{x}
u\|_{L^{2}}^{2}+\|\Lambda^{s}\partial_{x}b \|_{L^{2}}^{2})\right),
\end{align*}
\begin{align*}
 \|u\|_{L^{\infty}}^{2}+\|b\|_{L^{\infty}}^{2} \leq C\left(1+\|u\|_{L^{2}}^{2}+\|b\|_{L^{2}}^{2}+(\|
\nabla u\|_{L^{2}}^{2}+\|\nabla b\|_{L^{2}}^{2}) \log (e+\|\Lambda^{s}
u\|_{L^{2}}^{2}+\|\Lambda^{s}b \|_{L^{2}}^{2})\right).
\end{align*}
Substituting the above estimates into \eqref{KJHY5},
we arrive at
\begin{align}\label{KJHY6}
A'(t)+B(t)\leq m(t)\log (e+A(t))A(t)+n(t)\log (e+B(t))A(t),
\end{align}
where
\[A(t)=\|\Lambda^{s}u(t)\|_{L^{2}}^{2}
+\|\Lambda^{s}b(t)\|_{L^{2}}^{2},\qquad B(t)=\|\Lambda^{s}\partial_{x}
u\|_{L^{2}}^{2}+\|\Lambda^{s}\partial_{x}b \|_{L^{2}}^{2},\]
\[m(t)=C(1+\|\nabla u(t)\|_{L^{2}}^{2}+\|\nabla b(t)\|_{L^{2}}^{2}+\|u(t)\|_{L^{2}}^{2}+\|b(t)\|_{L^{2}}^{2}),\]
\[n(t)=C(\|\partial_{x}
\nabla u(t)\|_{L^{2}}+\|\partial_{x}
\nabla b(t)\|_{L^{2}}).\]
By the previously established $H^1$ estimate,
we have
\[
\sup_{0\leq t\leq T}
\big(\|u(t)\|_{H^1}^2+\|b(t)\|_{H^1}^2\big)
+
\int_0^T
\big(\|\partial_xu(t)\|_{H^1}^2
+\|\partial_xb(t)\|_{H^1}^2\big)\,\mathrm dt
\leq C(T).
\]
Consequently, it holds
\begin{align}\label{KJHY7}
\int_0^T m(t)\,\mathrm dt\leq C(T),
\qquad
\int_0^T n(t)\,\mathrm dt\leq C(T).
\end{align}
It remains to verify the growth condition on $n(t)$.
By the Sobolev interpolation inequality, we derive
\begin{align*}
n(t)&\leq C\Big(\|\partial_{x}
u(t)\|_{L^{2}}^{\frac{s-1}{s}}\|\Lambda^{s}\partial_{x}
u(t)\|_{L^{2}}^{\frac{1}{s}}+\|\partial_{x}
b(t)\|_{L^{2}}^{\frac{s-1}{s}}\|\Lambda^{s}\partial_{x}
b(t)\|_{L^{2}}^{\frac{1}{s}}\Big)
\\&\leq C\Big(\|\nabla
u(t)\|_{L^{2}}^{\frac{s-1}{s}}\|\Lambda^{s}\partial_{x}
u(t)\|_{L^{2}}^{\frac{1}{s}}+\|\nabla
b(t)\|_{L^{2}}^{\frac{s-1}{s}}\|\Lambda^{s}\partial_{x}
b(t)\|_{L^{2}}^{\frac{1}{s}}\Big)
\\&\leq C\Big(\|u(t)\|_{L^{2}}^{\frac{(s-1)^{2}}{s^{2}}}\|\Lambda^{s}
u(t)\|_{L^{2}}^{\frac{s-1}{s^{2}}}\|\Lambda^{s}\partial_{x}
u(t)\|_{L^{2}}^{\frac{1}{s}}
+\|b(t)\|_{L^{2}}^{\frac{(s-1)^{2}}{s^{2}}}\|\Lambda^{s}
b(t)\|_{L^{2}}^{\frac{s-1}{s^{2}}}\|\Lambda^{s}\partial_{x}
b(t)\|_{L^{2}}^{\frac{1}{s}}\Big)\\&\leq C\Big( \|\Lambda^{s}
u(t)\|_{L^{2}}^{\frac{s-1}{s^{2}}}\|\Lambda^{s}\partial_{x}
u(t)\|_{L^{2}}^{\frac{1}{s}}+ \|\Lambda^{s}
b(t)\|_{L^{2}}^{\frac{s-1}{s^{2}}}\|\Lambda^{s}\partial_{x}
b(t)\|_{L^{2}}^{\frac{1}{s}}\Big)\\&
\leq C A(t)^{\frac{s-1}{2s^{2}}}B(t)^{\frac{1}{2s}}.
\end{align*}
Consequently, we obtain
\begin{align}\label{KJHY8}
n(t)
\leq C A(t)^{\frac{s-1}{2s^{2}}}B(t)^{\frac{1}{2s}}.
\end{align}
Let
\[
\alpha=\frac{s-1}{2s^2},
\qquad
\beta=\frac{1}{2s}.
\]
Since $s>1$, we have $\alpha\geq 0$ and
$0<\beta<1$. Moreover, by \eqref{KJHY8},
\[
n(t)\leq C(A(t)+e)^\alpha
(A(t)+B(t)+e)^\beta.
\]
Since $A,B\geq 0$, inequality \eqref{KJHY6}
implies
\[
\begin{aligned}
A'(t)+B(t)
\leq
\big[m(t)\log(A(t)+e) +n(t)\log(A(t)+B(t)+e)\big]
(A(t)+e).
\end{aligned}
\]
In view of \eqref{KJHY7}, all the assumptions
of Lemma 2.7 in \cite{YeAAM} are satisfied
(with $l=f=0$). Therefore, we obtain
\[
\sup_{0\leq t\leq T}A(t)
+\int_0^T B(t)\,\mathrm dt
\leq C(T).
\]
This completes the proof of the propagation
of the $H^s$-regularity on $[0,T]$.

\vskip .3in \noindent
\textbf{Statements and Declarations:} The authors declare that there is no conflict of interest.

\vskip .1in \noindent
\textbf{Data availability:} Since this work is of a purely theoretical nature, no data sets were generated or analyzed.

\vskip .1in \noindent
\textbf{Declaration of AI Use:}
The authors acknowledge the use of AI tools for exploratory discussions and language refinement during the preparation of this work. All mathematical statements, proofs, and references were independently checked, revised, and finalized by the authors, who take full responsibility for the content of this paper.

\vskip .1in \noindent \textbf{Acknowledgments}\,\,
Ye was supported by the National Natural Science Foundation of China (Grant No. 12671274).

\end{document}